\documentclass[11pt, a4paper,leqno]{amsart}
\usepackage{amsmath,amsthm,amscd,amssymb,amsfonts, amsbsy}
\usepackage{latexsym}
\usepackage{txfonts}
\usepackage{exscale}
\usepackage{enumitem}

\usepackage[margin=1.35in]{geometry}
\usepackage[colorlinks,citecolor=red, linkcolor=red, pagebackref,hypertexnames=false]{hyperref}
\usepackage{pgf}
\usepackage{color}

\calclayout
\allowdisplaybreaks

\theoremstyle{plain}

\newtheorem{lemma}[equation]{Lemma}
\newtheorem{corollary}[equation]{Corollary}
\newtheorem{proposition}[equation]{Proposition}
\newtheorem{conjecture}[equation]{Conjecture}
\newtheorem{mytheorem}{Theorem}

\theoremstyle{definition}

\newtheorem{example}[equation]{Example}

\theoremstyle{remark}
\newtheorem{remark}[equation]{Remark}

\numberwithin{equation}{section}

\newcommand{\RR}{{\mathbb{R}}}
\newcommand{\CC}{\mathbb{C}}
\newcommand{\R}{\RR}
\newcommand{\C}{\CC}
\newcommand{\eps}{\varepsilon}
\newcommand{\dist}{\operatorname{dist}}
\newcommand{\dv}{\operatorname{div}}
\newcommand{\Dg}{\mathcal{D}}
\newcommand{\cR}{\mathcal{R}}
\newcommand{\AVYM}{\mathcal{M}}
\newcommand{\AVYB}{\mathcal{B}}
\DeclareMathOperator{\ord}{ord}
\DeclareMathOperator{\Real}{Re}
\DeclareMathOperator{\Span}{span}
\DeclareMathOperator{\rank}{rank}

\renewcommand*{\backref}[1]{}
\renewcommand*{\backrefalt}[4]{%
 \ifcase #1 (Not cited.)%
   \or        (Cited on page~#2.)%
    \else      (Cited on pages~#2.)%
    \fi}

\begin{document}

\allowdisplaybreaks[3]

\title{Lewis's conjecture on $p$-harmonic polynomials}

\author[M. Akman]{Murat Akman}
\address{{Murat Akman}\\
Department of Mathematical Sciences\\
University of Essex\\
Colchester CO4 3SQ, United Kingdom}
\email{murat.akman@essex.ac.uk}

\author[A. Vogel]{Andrew Vogel}
\address{{Andrew Vogel}\\
Department of Mathematics\\
Syracuse University\\
Syracuse, NY 13244, USA}
\email{alvogel@syr.edu}

\author[\"O. Yaz{\i}c{\i}]{\"Ozcan Yaz{\i}c{\i}}
\address{{\"Ozcan Yaz{\i}c{\i}}\\
Department of Mathematics\\
Middle East Technical University\\
Ankara 06800, T\"urkiye}
\email{oyazici@metu.edu.tr}


\begin{abstract}
Let $n\geq 2$, $1<p<\infty$, and $p\ne 2$. We prove that every real
$p$-harmonic polynomial in $\R^n$ is affine. It follows that a
nonconstant real analytic $p$-harmonic function on a domain in $\R^n$
has no critical points. To prove these results, we classify all nonzero
real homogeneous polynomials $u$ of degree $m\geq 2$ for which
$|\nabla u|^2$ divides $\nabla u\cdot D^2u\,\nabla u$. After an
orthogonal change of coordinates, each such polynomial is a nonzero
constant multiple of $x_1^m$ or, when $m$ is even, of
$(x_1^2+\cdots+x_r^2)^{m/2}$ with $2\leq r\leq n$. We also classify all
nonhomogeneous real polynomials with radial highest homogeneous term
that satisfy this divisibility condition, showing that they are radial
about some point. Finally, we characterize polynomial solutions of the
Dirichlet problem $-\dv(|\nabla u|^{p-2}\nabla u)=f$ in a bounded domain
$\Omega\subset\R^n$ with connected boundary, where $f$ is a positive
polynomial in $\Omega$. Without assuming boundary regularity, we show
that a real polynomial solution exists if and only if $\Omega$ is a
ball, $f$ is radial about its center, and $p=2k/(2k-1)$ for an integer
$k\geq 2$. Moreover, the solution is unique and radial about the center.
\end{abstract}

\maketitle

\section{Introduction and statement of main results}\label{sec:intro}

In this paper we prove the following conjecture. It arose from a
problem posed by Lewis in \cite{Lewis80}.

\begin{conjecture}\label{conj:lewis}
Let $\Omega$ be a connected open subset of $\R^n$, $n\geq 2$, and let
$1<p<\infty$, $p\ne 2$. If $u$ is a nonconstant real analytic
$p$-harmonic function in $\Omega$, then $\nabla u(x)\ne 0$ for every
$x\in\Omega$.
\end{conjecture}

By a domain we mean a nonempty connected open set. We say that a real-valued
function $u$ belongs to $W^{1,p}_{\rm loc}(\Omega)$ if $u$ and its first
weak derivatives are locally in $L^p(\Omega)$. Such a function is
$p$-harmonic in $\Omega$ if it is a weak solution of
\begin{equation}\label{eq:plap}
 \dv\big(|\nabla u|^{p-2}\nabla u\big)=0\quad\text{in }\Omega.
\end{equation}
That is,
\begin{equation}\label{eq:weak}
 \int_\Omega |\nabla u|^{p-2}\nabla u\cdot\nabla\varphi\,dx=0
 \qquad\text{for every }\varphi\in C_c^\infty(\Omega).
\end{equation}
Here $C_c^\infty(\Omega)$ denotes the space of smooth functions with
compact support in $\Omega$. We set $|\nabla u|^{p-2}\nabla u=0$
where $\nabla u=0$. A point $x_0$ at which $u$ is differentiable and
$\nabla u(x_0)=0$ is called a critical point of $u$.

As Lewis observed in \cite{Lewis80}, Conjecture~\ref{conj:lewis}
has the following equivalent formulation.
\begin{quote}
\itshape
Let $n\geq 2$, $1<p<\infty$ and $p\ne 2$. Every real homogeneous
$p$-harmonic polynomial of degree at least two in $\R^n$ vanishes
identically.
\end{quote}
A polynomial $P$ is homogeneous of degree $m$
if $P(tx)=t^mP(x)$ for all $t\in\R$ and $x\in\R^n$.

To see the equivalence, we first observe that a nonzero homogeneous
polynomial of degree at least two is real analytic and has a critical
point at the origin. Conversely, suppose that $u$ is as in
Conjecture~\ref{conj:lewis} and $\nabla u(x_0)=0$ for some $x_0\in\Omega$.
Since $u$ is real analytic and nonconstant, the Taylor expansion of
$u(x_0+x)-u(x_0)$ has a first nonzero term $P_m$, which is a homogeneous
polynomial of degree $m\geq 2$. For $t>0$, we define
\begin{equation}\label{eq:rescale}
 u_t(x)=\frac{u(x_0+tx)-u(x_0)}{t^m},\qquad t>0.
\end{equation}
On each fixed ball, a change of variables in \eqref{eq:weak} shows that
$u_t$ is $p$-harmonic for all sufficiently small $t$. Moreover, Taylor's
theorem implies that $u_t$ and $\nabla u_t$ converge uniformly on that
ball to $P_m$ and $\nabla P_m$, respectively. Because the map
$\xi\mapsto|\xi|^{p-2}\xi$ is continuous even at $0$, we can pass to the
limit in \eqref{eq:weak} and conclude that $P_m$ is $p$-harmonic in
$\R^n$.

Lewis proved Conjecture~\ref{conj:lewis} in the plane and ruled out
nonzero homogeneous quadratic solutions in every dimension
\cite{Lewis80}, while Tkachev \cite{Tkachev} settled the cubic case.
Lewis and the second author gave another proof in \cite[Theorem~1.1]{LV}.
They also treated degree four for $n\geq 3$ and degree five for $n=3$ in
\cite[Theorem~1.2]{LV}.

Manfredi and Sobral \cite{MS} showed that every real $p$-harmonic
polynomial is affine when $n\geq 3$ and $p\geq n-1/13$. For homogeneous
polynomials, Dai and Li \cite{DL} proved the same for $n\leq 4$ when
$1<p<\infty$, $p\ne 2$, and for $n\leq 8$ when $p>2$.

For a $C^2$ function $u$, we denote its gradient by $g=\nabla u$ and its
Hessian by $H=D^2u$, so that $\Delta u$ is the trace of $H$, and we set
\[
 G(u)=g\cdot g,\qquad q(u)=g^T H g,\qquad
 F_p(u)=G(u)\Delta u+(p-2)q(u),
\]
where $g^T$ is the transpose of $g$. When $u$ is real-valued, we
have $G=|\nabla u|^2$. We also have $\nabla G=2Hg$, so
$2q=\nabla u\cdot\nabla G$.

We denote by $\R[x_1,\ldots,x_n]$ and $\C[x_1,\ldots,x_n]$ the rings of
polynomials in $x_1,\ldots,x_n$ over the real numbers $\R$ and the
complex numbers $\C$. In either ring, we say that $P$ divides $Q$, and
write $P\mid Q$, if $Q=KP$ for some polynomial $K$ in that ring.
Otherwise, we write $P\nmid Q$. A nonconstant polynomial is irreducible
if it cannot be factored into two nonconstant polynomials in that ring.
For a nonzero polynomial $P$ and an irreducible polynomial $f$, the
multiplicity of $f$ in $P$ is the largest integer $j\geq 0$ such that
$f^j\mid P$.

Suppose now that $u\in\R[x_1,\ldots,x_n]$ is nonconstant and $p$-harmonic in
$\Omega$. On the nonempty open set $\{x\in\Omega:\nabla u(x)\ne 0\}$,
the vector field $|\nabla u|^{p-2}\nabla u$ is smooth, so \eqref{eq:plap}
holds pointwise. Expanding the divergence, we obtain
\[
 0=\dv\big(|\nabla u|^{p-2}\nabla u\big)
   =|\nabla u|^{p-4}\big(G\Delta u+(p-2)q\big).
\]
Dividing by $|\nabla u|^{p-4}$, we obtain
\begin{equation}\label{eq:p}
 F_p(u)=G\Delta u+(p-2)q=0
\end{equation}
on a nonempty open subset of $\Omega$. Because $F_p(u)$ is a polynomial,
\eqref{eq:p} holds on all of $\R^n$. Since $p\ne 2$, we can rewrite
\eqref{eq:p} as
\[
 q=KG,\qquad K=\frac{\Delta u}{2-p}\in\R[x_1,\ldots,x_n].
\]
Thus $G\mid q$. Wherever $G>0$, the quotient $q/G$ is the second
derivative of $u$ in the direction $\nabla u/|\nabla u|$.
We next state our first result.

\goodbreak
\begin{mytheorem}\label{thm:main}
Let $u$ be a nonzero real homogeneous polynomial of degree $m\geq 2$
in $n\geq 2$ variables. Then $G$ divides $q$ in $\R[x_1,\ldots,x_n]$
if and only if, after an orthogonal change of coordinates,
\begin{equation}\label{eq:list}
\begin{aligned}
 u(x)&=A x_1^m \qquad\text{or}\\
 u(x)&=A(x_1^2+\cdots+x_r^2)^{m/2},\qquad 2\leq r\leq n,
\end{aligned}
\end{equation}
where $A$ is a nonzero real constant, and $m$ is even when
$u(x)=A(x_1^2+\cdots+x_r^2)^{m/2}$.
\end{mytheorem}
For either polynomial in \eqref{eq:list}, with the convention $r=1$ in
the first case, using \eqref{eq:direct} below, we see that
\eqref{eq:p} holds precisely when
\[
 r-1+(p-1)(m-1)=0.
\]
Since $r\geq 1$, $m\geq 2$, and $p>1$, the left-hand side is strictly
positive, so this equation has no solution. In addition, if a polynomial
satisfies \eqref{eq:p}, then its homogeneous part of highest degree does
as well. As proved in Section~\ref{sec:corollaries}, from these facts we
obtain the following corollary. Here a function $u$ is affine if
$u(x)=a\cdot x+b$ for some $a\in\R^n$ and $b\in\R$.

\begin{corollary}\label{cor:p}
Let $n\geq 2$, $1<p<\infty$ and $p\ne 2$. Every real polynomial
satisfying \eqref{eq:p} in $\R^n$ is affine. In particular, every real
polynomial which is $p$-harmonic on a nonempty open subset of $\R^n$
is affine. Consequently, every homogeneous $p$-harmonic polynomial of
degree at least two vanishes identically.
\end{corollary}

Applying Corollary~\ref{cor:p} to $P_m$ in the Taylor expansion above
proves Conjecture~\ref{conj:lewis}. The same argument applies to smooth
functions whenever there is a first nonzero Taylor term.

\begin{corollary}\label{cor:analytic}
Let $\Omega\subset\R^n$, $n\geq 2$, be a domain and let $1<p<\infty$,
$p\ne 2$. If $u$ is real analytic, $p$-harmonic and nonconstant in
$\Omega$, then $\nabla u$ does not vanish in $\Omega$.
More generally, if $u\in C^\infty(\Omega)$ is $p$-harmonic and
$\nabla u(x_0)=0$ at some $x_0\in\Omega$, then $u-u(x_0)$ vanishes
to infinite order at $x_0$.
\end{corollary}

Here the order of vanishing of $u-u(x_0)$ at $x_0$ is the degree of
the first nonzero term in its Taylor expansion. The order is infinite
if all derivatives of $u-u(x_0)$ vanish at $x_0$.

\begin{remark}\label{rem:sharpness}
We give a few examples concerning the hypotheses of
Theorem~\ref{thm:main} and Corollary~\ref{cor:p}.
For $p\leq 1$ we consider only the polynomial identity \eqref{eq:p}.
\begin{enumerate}[label=(\alph*)]
\item If $p=2$, then $u(x)=x_1x_2$ is harmonic. In this case
$G=x_1^2+x_2^2$ does not divide $q=2x_1x_2$.
\item If $p=1$, the first polynomial in \eqref{eq:list} satisfies
\eqref{eq:p} for every $m\geq 2$.
\item The second polynomial in \eqref{eq:list} satisfies \eqref{eq:p}
if and only if
\[
 p=1-\frac{r-1}{m-1}<1.
\]
For $m=4$, we obtain $p=(4-r)/3$, as in \cite[Theorem~1.2]{LV}.
\item The assumption that the coefficients are real is essential.
For $n\geq 3$ and $m\geq 2$, we set $\ell=x_1+i x_2$ and $u=\ell^{m-1}x_3$.
With the bilinear product $g\cdot g=\sum_{j=1}^n g_j^2$, we find
\[
 G=\ell^{2m-2},\qquad q=0,\qquad \Delta u=0.
\]
Hence \eqref{eq:p} holds for every $p\in\C$. Here $\ell$ is characteristic
in the sense of Section~\ref{sec:factors}, with multiplicity $m-1$ in $u$
and $2m-2$ in $G$, so the conclusion of Lemma~\ref{lem:factor} can fail
without the real-coefficient assumption.
\end{enumerate}
\end{remark}

Theorem~\ref{thm:main} classifies homogeneous polynomials satisfying
$G(u)\mid q(u)$. It is natural to ask what can be said for
nonhomogeneous polynomials satisfying the same divisibility condition.
When the highest homogeneous term is radial, we obtain a complete
classification in all dimensions.

\begin{mytheorem}\label{avybc:thmb}
Let $u$ be a real polynomial of degree $2m$ in $\R^n$, where $n\geq 2$
and $m\geq 1$. Suppose its highest homogeneous term is $c|x|^{2m}$,
with $c\ne 0$. Then $G(u)$ divides $q(u)$ if and only if
\[
 u(x)=P(|x-a|^2)
\]
for some $a\in\R^n$ and some real polynomial $P$ in one variable.
\end{mytheorem}

The same divisibility condition also appears in the Dirichlet problem for
the $p$-Poisson equation with a positive polynomial right-hand side.
Combining Theorem~\ref{thm:main} and Theorem~\ref{avybc:thmb}, we obtain
the following geometric characterization of balls.

\begin{mytheorem}\label{avybc:thmc}
Let $\Omega\subset\R^n$, $n\geq 2$, be a bounded domain with connected
boundary. Let $1<p<\infty$, $p\ne 2$, and let $f$ be a real polynomial
with $f>0$ in $\Omega$. The Dirichlet problem
\begin{equation}\label{avybc:problem}
 -\dv\big(|\nabla u|^{p-2}\nabla u\big)=f\quad\text{in }\Omega,\qquad
 u=0\quad\text{on }\partial\Omega
\end{equation}
has a real polynomial solution if and only if
\[
 \Omega=B_R(a),\qquad f(x)=P(|x-a|^2),\qquad p=\frac{2k}{2k-1}
\]
for some $a\in\R^n$, $R>0$, real polynomial $P$ in one variable and
integer $k\geq 2$. Moreover, the polynomial solution is unique and radial
about $a$.
\end{mytheorem}

Here $B_R(a)=\{x\in\R^n:|x-a|<R\}$ denotes the open ball of radius $R$
centered at $a$. By a solution of \eqref{avybc:problem}, we mean a
polynomial that vanishes at every point of $\partial\Omega$ and
satisfies
\[
 \int_\Omega |\nabla u|^{p-2}\nabla u\cdot\nabla\varphi\,dx
 =\int_\Omega f\varphi\,dx\qquad\text{for every }\varphi\in C_c^\infty(\Omega).
\]
We again set $|\nabla u|^{p-2}\nabla u=0$ where $\nabla u=0$, and we
impose no smoothness assumption on $\partial\Omega$.

\subsection*{Outline of the proof of Theorem~\ref{thm:main}}
We identify $b+id\in\C^n$, where $b,d\in\R^n$, with $(b,d)\in\R^{2n}$ and
extend each polynomial on $\R^n$ to $\C^n$ without changing its symbol.
In particular,
\begin{equation}\label{eq:G_complex}
 G(x)=\sum_{j=1}^n\big(\partial_j u(x)\big)^2,\qquad x\in\C^n,
\end{equation}
where $\partial_j u$ denotes the partial derivative with respect to $x_j$.

Suppose that $q=KG$ for some polynomial $K$. Our first main step is to
show that $u$ vanishes at every complex zero of $G$. Over $\R^n$, this
is trivial. Indeed, $G=|\nabla u|^2=0$ forces $\nabla u=0$. We then use
Euler's identity $x\cdot\nabla u=mu$, which can be obtained by
differentiating $u(tx)=t^mu(x)$ at $t=1$. It follows that $u=0$. Over
$\C^n$, however, a nonzero vector $g$ can still satisfy $g\cdot g=0$.

For $x\ne 0$, we write
$[x]=\{\lambda x:\lambda\in\C\}$. By homogeneity of $u$ and $G$, it can
be easily seen that the conditions $G(x)=0$ and $u(x)\ne 0$ depend only
on $[x]$. Each such line
meets $\{u=1\}$ in $m$ points determined by $\lambda^m u(x)=1$. Showing
that $u(x)=0$ whenever $G(x)=0$ therefore reduces to proving that
\begin{equation}\label{eq:X}
 X=\{x\in\C^n:u(x)=1,\ G(x)=0\}
\end{equation}
is empty.

Because $g\cdot\nabla G=2q=2KG$ and $g\cdot\nabla u=G$, the local flow
of $\gamma'(s)=g(\gamma(s))$ with $\gamma(0)\in X$ remains in $X$ for
small $s\in\C$. If $X$ is nonempty, we can minimize on $X$ the function
$\rho$ introduced in Section~\ref{sec:rho}, which is the square of the
Lie norm. Both $\rho$ and its complex gradient are constant on certain
complex discs. At a minimizer $x\in X$,
those discs control how closely any holomorphic curve in $X$ through $x$
can approximate the complex line along $\eta=\partial_w\rho(x)$. Under
the complex bilinear dot product $x\cdot y=\sum_{j=1}^n x_jy_j$, the
vectors $\eta$ and $g(x)$ are nonzero and satisfy
$\eta\cdot\eta=g(x)\cdot g(x)=\eta\cdot g(x)=0$. Thus they are either
linearly independent or parallel.

The rest of Section~\ref{sec:rho} rules out both possibilities to prove
Proposition~\ref{prop:empty}. When $\eta$ and $g(x)$ are linearly
independent, we construct a nonconstant holomorphic curve in the
intersection of $X$ with a three-dimensional affine slice through $x$,
without assuming that $X$ is smooth. We then perturb this curve along
the gradient flow to violate the contact bound. When $\eta$ and $g(x)$
are parallel, differentiating $z'\cdot z'=0$ twice along the flow
trajectory $z$ through $x$ shows that $H(x)g(x)\cdot H(x)g(x)=0$. This
allows us to parametrize $X$ near $x$ as a holomorphic graph, and
evaluating the tangency condition for $g$ along that graph leads to a
contradiction.

From $X=\varnothing$, homogeneity implies that $u=0$ wherever $G=0$ in
$\C^n$. Every irreducible factor of $G$ then divides $u$, and
determining the exact multiplicity in $G$ of each irreducible factor of
$u$ leaves only the forms in \eqref{eq:list} via the identity
$2\deg u-\deg G=2$.

\subsection*{Plan of the paper}
In Section~\ref{sec:rho}, we introduce the function $\rho$, prove the
complex disc and contact estimates in Lemmas~\ref{lem:disc}
and~\ref{lem:contact}, and prove Proposition~\ref{prop:empty}. In
Section~\ref{sec:factors}, we pass from the zeros of $G$ to its
irreducible factors, compute their multiplicities in
Lemma~\ref{lem:factor}, and complete the proof of
Theorem~\ref{thm:main}. In Section~\ref{sec:corollaries}, we prove
Corollaries~\ref{cor:p} and~\ref{cor:analytic}, verify
Remark~\ref{rem:sharpness}, and prove Corollary~\ref{cor:taylor} on the
first nonzero Taylor term at a critical point together with
Example~\ref{ex:eikonal}. In Section~\ref{avybc:sec}, we carry out a weighted scaling calculation
to prove Theorem~\ref{avybc:thmb}. We then analyze the set of maxima of
a polynomial solution of \eqref{avybc:problem}, apply the same scaling
calculation in coordinates normal to this set, and prove
Theorem~\ref{avybc:thmc}.

\subsection*{Acknowledgement}
When we learned of \cite{MS}, we were building on \cite{LV} to prove
Conjecture~\ref{conj:lewis} in all dimensions. Google's Gemini Neon
pointed out to us the connection with complex projective space, which
we had missed. After \cite{LMZ} appeared, where Li, Ma, and Zhu also
proved the homogeneous classification of Theorem~\ref{thm:main} in
\cite[Theorem~1.4]{LMZ}, we decided to post our paper on arXiv.

\section{An exhaustion function and the order of contact}\label{sec:rho}

For $x=b+id\in\C^n$ with $b,d\in\R^n$, we write $\bar x=b-id$. We define
a bilinear form and a norm on $\C^n$ by
\begin{equation}\label{eq:bilinear}
 x\cdot y=\sum_{j=1}^n x_jy_j,\qquad |x|^2=x\cdot\bar x.
\end{equation}
These extend the Euclidean inner product and norm from $\R^n$. Under the
identification of $\C^n$ with $\R^{2n}$, $|x|$ is the Euclidean norm. We
write $\dist$ for the Euclidean distance.

Throughout the paper, orthogonality refers to the bilinear form in
\eqref{eq:bilinear}. Thus we write $v^\perp=\{h\in\C^n:v\cdot h=0\}$. A
nonzero vector $v\in\C^n$ is called \emph{null} if $v\cdot v=0$.
For a holomorphic function $u$ we use
$\nabla u$ and $D^2u$ for its gradient and Hessian with respect to
the complex variables.

We shall need a function $\rho$ whose level sets contain complex discs.
For $w\in\C^n$, we define
\[
 r(w)=|w|^2,\quad Q(w)=w\cdot w,\quad
 L(w)=\big(r(w)^2-|Q(w)|^2\big)^{1/2},\quad
 \rho(w)=r(w)+L(w).
\]
Thus $\rho$ is the square of the Lie norm on $\C^n$, as in
Morimoto~\cite[p.~177]{Morimoto}.
If $w=b+id$ with $b,d\in\R^n$, then
\[
 L(w)^2=4\big(|b|^2|d|^2-(b\cdot d)^2\big).
\]
In particular, $L(w)$ is twice the area of the parallelogram spanned
by $b$ and $d$. It vanishes precisely on the closed set
\[
 \cR=\{\lambda b:\lambda\in\C,\ b\in\R^n\}.
\]
It follows that $\rho$ is continuous on $\C^n$ and smooth off $\cR$.
Moreover,
\begin{equation}\label{eq:rho_bounds}
 |w|^2\leq \rho(w)\leq 2|w|^2,\qquad w\in\C^n.
\end{equation}
In particular, $\rho$ is an \textit{exhaustion function}, that is, each set
$\{w:\rho(w)\leq c\}$, $c\in\R$, is compact. Hence $\rho$ attains its
minimum on every nonempty closed subset of $\C^n$.

For $w\notin\cR$ we denote by $\partial_w\rho(w)$ the unique vector
$\eta\in\C^n$ for which the real differential of $\rho$ satisfies
\[
 d\rho_w(h)=2\Real(\eta\cdot h),\qquad h\in\C^n.
\]
We write $\Real z$ and $\operatorname{Im}z$ for the real and imaginary
parts of $z$, respectively.
The following lemma describes the complex disc through $w$ on which both
$\rho$ and $\partial_w\rho$ are constant.

\begin{lemma}\label{lem:disc}
Let $w\in\C^n\setminus\cR$ and let $\eta=\partial_w\rho(w)$. Then
\begin{equation}\label{eq:eta}
\begin{aligned}
 \eta&=\frac{\rho(w)\bar w-\overline{Q(w)}w}{L(w)},&
 \eta\cdot\eta&=0,\\
 w&=\frac{\bar\eta}{2}+t\eta,&
 t&=\frac{Q(w)}{2\rho(w)},\qquad |t|<\frac12.
\end{aligned}
\end{equation}
For each $\tau\in\C$, let $w_\tau=\bar\eta/2+\tau\eta$. If $|\tau|<1/2$, then
$w_\tau\notin\cR$ and
\begin{equation}\label{eq:disc_const}
 \rho(w_\tau)=\frac{|\eta|^2}{2}=\rho(w),\qquad
 \partial_w\rho(w_\tau)=\eta.
\end{equation}
If $|\tau|=1/2$, then $w_\tau\in\cR$ and $\rho(w_\tau)=\rho(w)$.
\end{lemma}

\begin{proof}
We write $r=r(w)$, $Q=Q(w)$, $L=L(w)$ and $\rho=\rho(w)$.
Differentiating $L^2=r^2-|Q|^2$, we obtain
\[
 \partial_w L=\frac{r\bar w-\bar Qw}{L}.
\]
Adding $\partial_w r=\bar w$, we obtain the formula for $\eta$ in
\eqref{eq:eta}. Since $\rho=r+L$, we have
\[
 \rho^2+|Q|^2=2r\rho,\qquad \rho^2-|Q|^2=2L\rho.
\]
Consequently,
\begin{align*}
 L^2(\eta\cdot\eta)&=\bar Q\big(\rho^2-2r\rho+|Q|^2\big)=0,\\
 L^2|\eta|^2&=r\big(\rho^2+|Q|^2\big)-2\rho|Q|^2=2\rho L^2,\\
 L\big(\bar\eta+(Q/\rho)\eta\big)&=(\rho^2-|Q|^2)w/\rho=2Lw.
\end{align*}
As $L>0$, we obtain $|\eta|^2=2\rho$ and $w=\bar\eta/2+t\eta$.
Also $|Q|<r<\rho$, so $|t|<1/2$.

Next, suppose that $|\tau|\leq 1/2$. Using $\eta\cdot\eta=0$, we find that
\[
 r(w_\tau)=\left(\tfrac14+|\tau|^2\right)|\eta|^2,\qquad
 Q(w_\tau)=\tau|\eta|^2,\qquad
 L(w_\tau)=\left(\tfrac14-|\tau|^2\right)|\eta|^2.
\]
It follows that $\rho(w_\tau)=|\eta|^2/2$ and that $w_\tau\in\cR$
precisely when $|\tau|=1/2$. Finally,
\[
 \rho(w_\tau)\overline{w_\tau}-\overline{Q(w_\tau)}w_\tau
 =\left(\tfrac14-|\tau|^2\right)|\eta|^2\eta=L(w_\tau)\eta.
\]
For $|\tau|<1/2$ we can divide by $L(w_\tau)$. This proves
\eqref{eq:disc_const}.
\end{proof}

We next use \eqref{eq:disc_const} to estimate the order of contact
of a holomorphic curve with a complex line. By a holomorphic curve
through $x$ in $E\subset\C^n$ we mean a holomorphic map $\gamma$ from
a neighborhood of $0$ in $\C$ into $E$ with $\gamma(0)=x$.
We write $h(s)=O(s^k)$ if $|h(s)|\leq C|s|^k$ for small $|s|$ and
some constant $C$. This notation applies to both scalars and vectors.

\begin{lemma}\label{lem:contact}
Suppose that $x\in E\setminus\cR$ minimizes $\rho$ on $E\subset\C^n$,
and let $\eta=\partial_w\rho(x)$. If $\gamma$ is a holomorphic curve
through $x$ in $E$, then for every integer $k\geq 1$ and every
holomorphic function $\lambda$ near $0$ with $\lambda(0)=0$, we have
\begin{equation}\label{eq:contact}
 \gamma(s)-x=\lambda(s)\eta+O(s^k)
 \quad\Longrightarrow\quad
 \eta\cdot\big(\gamma(s)-x\big)=O(s^{2k}).
\end{equation}
\end{lemma}

\begin{proof}
We take $t$ as in \eqref{eq:eta} with $w=x$ and write
$\tau(s)=t+\lambda(s)$. By \eqref{eq:eta} and the assumption on $\gamma$,
we have
\begin{equation}\label{eq:gamma_decomp}
 \gamma(s)=w_{\tau(s)}+\delta(s),\qquad \delta(s)=O(s^k).
\end{equation}
For small $|s|$, the points $w_{\tau(s)}$ stay in a compact subset of
$\C^n\setminus\cR$. Using Taylor's theorem at $w_{\tau(s)}$, together with
\eqref{eq:disc_const} and \eqref{eq:gamma_decomp}, we get
\begin{equation}\label{eq:contact_lower}
 0\leq \rho(\gamma(s))-\rho(x)
   =2\Real\big(\eta\cdot\delta(s)\big)+O(|s|^{2k}),
\end{equation}
where the left-hand inequality holds because $x$ minimizes $\rho$ on
$E$. We set $h(s)=\eta\cdot(\gamma(s)-x)$. Since $\gamma(0)=x$, we have
$h(0)=0$, so the Taylor series of $h$ near $0$ takes the form
\begin{equation}\label{eq:h_taylor}
 h(s)=\sum_{j=1}^\infty c_j s^j.
\end{equation}
Since $\eta\cdot\eta=0$ by \eqref{eq:eta}, we have
$h(s)=\eta\cdot\delta(s)$. From \eqref{eq:contact_lower}, it follows
that $\Real h(s)\geq -C|s|^{2k}$ for small $|s|$ and some constant
$C>0$. Suppose that there is a nonzero term of degree less than $2k$ in
\eqref{eq:h_taylor}, and let $c_js^j$ be the first such term, where
$1\leq j<2k$ and $c_j\ne 0$. We choose $\theta\in\R$ such that
$c_je^{ij\theta}=-|c_j|$. With $s=\eps e^{i\theta}$ and
$\eps\downarrow 0$, we find $\Real h(s)=-|c_j|\eps^j+O(\eps^{j+1})$,
which contradicts \eqref{eq:contact_lower}. Therefore $h(s)=O(s^{2k})$,
proving \eqref{eq:contact}.
\end{proof}

We record two immediate consequences of Lemmas~\ref{lem:disc}
and~\ref{lem:contact}. First, suppose that
$\gamma(s)=x+s^dv+O(s^{d+1})$ is a nonconstant holomorphic curve in $E$
through $x$, with $d\geq 1$ and $v\ne 0$. Taking $\lambda=0$ and $k=d$ in \eqref{eq:contact}, we obtain
$\eta\cdot(\gamma(s)-x)=O(s^{2d})$. Since
$2d>d$, it follows that
\begin{equation}\label{eq:first_ortho}
 \eta\cdot v=0.
\end{equation}
Second, taking $\tau=1/2$ in Lemma~\ref{lem:disc} with $w=x$, we see
that the complex line $x+\C\eta$ contains the real point
\begin{equation}\label{eq:real_pt}
 x+\Bigl(\frac12-t\Bigr)\eta=\frac{\bar\eta+\eta}{2}\in\R^n\subset\cR.
\end{equation}

We next state a simple linear-algebra lemma on pairs of orthogonal
null vectors.

\begin{lemma}\label{lem:frame}
Let $e_1,e_2\in\C^n$ be linearly independent null vectors with
$e_1\cdot e_2=0$. Then $n\geq 4$, and there exist null vectors
$f_1,f_2\in\C^n$ such that $e_1,e_2,f_1,f_2$ are linearly independent
and satisfy
\begin{equation}\label{eq:frame}
 e_i\cdot e_j=f_i\cdot f_j=0,\qquad e_i\cdot f_j=\delta_{ij}
 \qquad (i,j\in\{1,2\}).
\end{equation}
Moreover, if $V=\Span_\C\{e_1,e_2,f_1,f_2\}$,
$W=\Span_\C\{e_1,e_2\}$, and $E=V^\perp$, then $V$ is
nondegenerate of dimension $4$, and
\begin{equation}\label{eq:split}
 \C^n=V\oplus E,\qquad W^\perp=W\oplus E.
\end{equation}
\end{lemma}

\begin{proof}
Since $e_1$ and $e_2$ are linearly independent, the $2\times n$ matrix
with rows $e_1$ and $e_2$ has rank $2$. Hence there exist
$a_1,a_2\in\C^n$ with $e_i\cdot a_j=\delta_{ij}$ for $i,j\in\{1,2\}$.
We define
\[
 f_j=a_j-\frac12\sum_{i=1}^2 (a_i\cdot a_j)e_i\qquad (j=1,2).
\]
Because $e_i\cdot e_k=0$ and $e_i\cdot a_j=\delta_{ij}$, by direct
expansion we obtain
\[
 e_i\cdot f_j=e_i\cdot a_j=\delta_{ij},\qquad
 f_j\cdot f_k=a_j\cdot a_k-\frac12(a_k\cdot a_j)-\frac12(a_j\cdot a_k)=0.
\]
This proves \eqref{eq:frame}.

For any $v=\alpha_1 e_1+\alpha_2 e_2+\beta_1 f_1+\beta_2 f_2\in V$,
from \eqref{eq:frame} we obtain
\begin{equation}\label{eq:V_coords}
 v\cdot f_i=\alpha_i,\qquad v\cdot e_i=\beta_i\qquad (i=1,2).
\end{equation}
If $v=0$, then $\alpha_1=\alpha_2=\beta_1=\beta_2=0$ by
\eqref{eq:V_coords}. Hence $e_1,e_2,f_1,f_2$ are linearly independent,
so $n\geq 4$ and $\dim V=4$. By \eqref{eq:V_coords} again, any $v\in V$
orthogonal to $V$ must vanish. Thus
$V$ is nondegenerate, and hence $\C^n=V\oplus E$. For any vector $w\in\C^n$, we can write uniquely
$w=\alpha_1 e_1+\alpha_2 e_2+\beta_1 f_1+\beta_2 f_2+w_E$ with
$w_E\in E$. Using \eqref{eq:frame}, we get $e_i\cdot w=\beta_i$ for
$i=1,2$. Thus $w\in W^\perp$ if and only if $\beta_1=\beta_2=0$. This
proves \eqref{eq:split}.
\end{proof}

Recall the notation in Section~\ref{sec:intro}. We next show that every
complex zero of $G$ is also a zero of $u$. By homogeneity, it suffices
to prove the following proposition.

\begin{proposition}\label{prop:empty}
Let $u$ be a nonzero real homogeneous polynomial of degree $m\geq 2$
in $n\geq 2$ variables. Suppose that $q=KG$ for some
$K\in\R[x_1,\ldots,x_n]$. Then
\[
 X=\{x\in\C^n:u(x)=1,\ G(x)=0\}=\varnothing.
\]
\end{proposition}

\begin{proof}
We write $\Dg=g\cdot\nabla$, applied component by component to
vector-valued functions, and we denote by $I$ the $n\times n$ identity
matrix. From Euler's identities and differentiation of $G=g\cdot g$, we
obtain
\begin{equation}\label{eq:euler}
 z\cdot g(z)=mu(z),\qquad H(z)z=(m-1)g(z),\qquad \nabla G=2Hg.
\end{equation}
On $X$, where $u=1$ and $G=0$, it follows from \eqref{eq:euler} that
\begin{equation}\label{eq:onX}
 z\cdot g(z)=m,\qquad z\cdot H(z)g(z)=0,\qquad g(z)\ne 0.
\end{equation}
Here the second identity holds because
$z\cdot H(z)g(z)=(m-1)g(z)\cdot g(z)=(m-1)G(z)=0$.

We first verify that
\begin{equation}\label{eq:disjoint_R}
 X\cap\cR=\varnothing.
\end{equation}
Indeed, suppose that $z=\lambda b\in X\cap\cR$ with $\lambda\in\C$ and
$b\in\R^n$. Since $u(z)=1$, we have $\lambda\ne 0$. By homogeneity, we
get $0=G(z)=\lambda^{2m-2}G(b)$, and hence $G(b)=0$. Because $u$ has
real coefficients, $g(b)$ is real. From $G(b)=|g(b)|^2=0$, it follows
that $g(b)=0$. Using \eqref{eq:euler}, we obtain $u(b)=0$ and hence
$u(z)=0$, from which we reach a contradiction. This proves
\eqref{eq:disjoint_R}.

Next, using $q=KG$ and \eqref{eq:euler}, we obtain
\begin{equation}\label{eq:flow}
 \Dg u=G,\qquad \Dg G=2q=2KG.
\end{equation}
We take the gradient of the second identity in \eqref{eq:flow}. Because
$H$ is symmetric, by the product rule we get
\[
 H\nabla G+\Dg(\nabla G)=\nabla(\Dg G)=2K\nabla G+2G\nabla K.
\]
Using \eqref{eq:euler}, we get
\begin{equation}\label{eq:DHg}
 \Dg(Hg)=(2KI-H)Hg+G\nabla K.
\end{equation}

We let $\Phi_\tau(y)$ be the local holomorphic flow of $g$ which solves
$\partial_\tau\Phi_\tau(y)=g(\Phi_\tau(y))$ with $\Phi_0(y)=y$. For
each $x\in\C^n$, the map $(\tau,y)\mapsto\Phi_\tau(y)$ is holomorphic
near $(0,x)$. Along every flow curve, using \eqref{eq:flow}, we obtain
\begin{equation}\label{eq:G_ode}
 \frac{d}{d\tau}G(\Phi_\tau(y))=2K(\Phi_\tau(y))G(\Phi_\tau(y)).
\end{equation}
If $y\in X$, then $G(\Phi_0(y))=0$. Since \eqref{eq:G_ode} is linear
and homogeneous in $G(\Phi_\tau(y))$, by uniqueness we have
$G(\Phi_\tau(y))=0$ for small $\tau$. From the first identity in
\eqref{eq:flow}, it follows that $\frac{d}{d\tau}u(\Phi_\tau(y))=0$, so
$u(\Phi_\tau(y))=1$. Hence $\Phi_\tau$ preserves $X$ for small $\tau$.

Suppose now that $x\in X$ satisfies $H(x)g(x)=0$. Along
$\tau\mapsto\Phi_\tau(x)$, we have $G(\Phi_\tau(x))=0$. Using
\eqref{eq:DHg}, we obtain
\[
 \frac{d}{d\tau}\big(H(\Phi_\tau(x))g(\Phi_\tau(x))\big)
 =\big(2K(\Phi_\tau(x))I-H(\Phi_\tau(x))\big)
  H(\Phi_\tau(x))g(\Phi_\tau(x)),
\]
with initial value $H(x)g(x)=0$ at $\tau=0$. By uniqueness, we get
$H(\Phi_\tau(x))g(\Phi_\tau(x))=0$ for small $\tau$.
Since $\partial_\tau^2\Phi_\tau(x)=H(\Phi_\tau(x))g(\Phi_\tau(x))$,
we obtain
\begin{equation}\label{eq:line_flow}
 \Phi_\tau(x)=x+\tau g(x)\qquad\text{for small }\tau.
\end{equation}
Because $u-1$ and $G$ are polynomials vanishing on this local line,
they vanish on the entire affine line. Thus $x+\C g(x)\subset X$.

Now suppose to the contrary that $X$ is nonempty. Since $X$ is closed
and $\rho$ is an exhaustion function by \eqref{eq:rho_bounds}, $\rho$
attains its minimum on $X$ at some point $x\in X$. By
\eqref{eq:disjoint_R}, we have $x\notin\cR$. We set
$\eta=\partial_w\rho(x)$. By Lemma~\ref{lem:disc}, $\eta$ is a nonzero
null vector. By \eqref{eq:real_pt}, the line $x+\C\eta$ meets $\cR$. Because
$X\cap\cR=\varnothing$ by \eqref{eq:disjoint_R}, this line cannot lie in
$X$.

The curve $\tau\mapsto\Phi_\tau(x)$ lies in $X$ and passes through $x$
with derivative $g(x)$ at $\tau=0$. By \eqref{eq:onX}, $g(x)\ne 0$.
Applying \eqref{eq:first_ortho}, we obtain
\begin{equation}\label{eq:ortho}
 \eta\cdot g(x)=0.
\end{equation}
Since $G(x)=0$, both $\eta$ and $g(x)$ are nonzero orthogonal null
vectors. Thus they are either linearly independent or parallel. We rule
out both cases. In both cases below, Lemma~\ref{lem:frame} implies
$n\geq 4$, so dimensions $n<4$ are already excluded.

\medskip
\noindent\emph{Case 1. The vectors $\eta$ and $g(x)$ are linearly independent.}
We set $e_1=\eta$ and $e_2=g(x)$. By \eqref{eq:eta}, \eqref{eq:ortho} and
$G(x)=0$, Lemma~\ref{lem:frame} applies. Hence $n\geq 4$, and we obtain
null vectors $f_1,f_2\in\C^n$ and subspaces $V$,
$W=\Span_\C\{e_1,e_2\}$ and $E=V^\perp$ satisfying
\eqref{eq:frame} and \eqref{eq:split}.

Suppose that $y(s)=x+s^dv+O(s^{d+1})$ is a nonconstant holomorphic curve
in $X$ through $x$, with $d\geq 1$ and $v\ne 0$. Expanding $u(y(s))=1$ to order $s^d$, we obtain $g(x)\cdot v=0$. From
\eqref{eq:first_ortho}, we also have $\eta\cdot v=0$. Using
\eqref{eq:split}, we obtain
\begin{equation}\label{eq:init_dir}
 v\in W^\perp=W\oplus E.
\end{equation}
We consider the three-dimensional affine slice
\begin{equation}\label{eq:slice}
 \mathcal S=x+\Span_\C\{e_1,f_1,f_2\}.
\end{equation}
By \eqref{eq:frame} and \eqref{eq:split}, we have
$(W\oplus E)\cap\Span_\C\{e_1,f_1,f_2\}=\C e_1$. Hence
every first nonzero direction of a holomorphic curve in $X\cap\mathcal S$
through $x$ lies in $\C e_1$.

We construct a nonconstant holomorphic curve in $X\cap\mathcal S$
through $x$, without assuming that $X$ is smooth. We define
\[
 U(\alpha,\gamma,\delta)=u(x+\alpha e_1+\gamma f_1+\delta f_2)-1.
\]
At the origin we have $U=0$ and $\partial_\delta U=g(x)\cdot f_2=1$,
by \eqref{eq:frame}. By the holomorphic implicit function theorem, there exists a holomorphic
function $h(\alpha,\gamma)$ near $(0,0)$ such that
$h(0,0)=0$ and
\begin{equation}\label{eq:U_imp}
 U(\alpha,\gamma,h(\alpha,\gamma))=0.
\end{equation}
Differentiating \eqref{eq:U_imp} at $(0,0)$ and using
$g(x)\cdot e_1=g(x)\cdot f_1=0$, we obtain $Dh(0,0)=0$. Next, we define
\[
 B(\alpha,\gamma)=G\big(x+\alpha e_1+\gamma f_1+h(\alpha,\gamma)f_2\big).
\]
Then $B(0,0)=0$. The function $\gamma\mapsto B(0,\gamma)$ cannot
vanish identically near $0$, for otherwise \eqref{eq:U_imp} would make
$\gamma\mapsto x+\gamma f_1+h(0,\gamma)f_2$ a holomorphic curve in $X$
through $x$ with initial direction $f_1$, contradicting
\eqref{eq:init_dir} since $e_1\cdot f_1=1$ by \eqref{eq:frame}.

Thus $B(0,\gamma)$ vanishes to some finite positive order $N\geq 1$ at
$\gamma=0$. By the Weierstrass preparation theorem, near $(0,0)$ we have
$B(\alpha,\gamma)=\omega(\alpha,\gamma)W_0(\alpha,\gamma)$, where
$\omega$ is holomorphic with $\omega(0,0)\ne 0$ and
\[
 W_0(\alpha,\gamma)=\gamma^N+\sum_{j=1}^N a_j(\alpha)\gamma^{N-j}
\]
has coefficients $a_j$ holomorphic near $0$ with $a_j(0)=0$. To
construct a convergent branch of roots, we denote by $\mathcal O_1$ the
ring of convergent power series in $\alpha$ at $0$ and by $\mathcal M_1$
its field of fractions. We view $W_0$ as a polynomial in $\gamma$ over
$\mathcal M_1$. We let $R=\gcd(W_0,\partial_\gamma W_0)$ be the monic
greatest common divisor in $\mathcal M_1[\gamma]$. Then we can factor
$W_0$ as $W_0=W_1R$, where $W_1$ and $R$ are monic polynomials in
$\mathcal M_1[\gamma]$. Since $\mathcal O_1$ is a unique factorization
domain and $W_0$ is monic in $\mathcal O_1[\gamma]$, it follows from
Gauss's lemma that both $W_1$ and $R$ belong to $\mathcal O_1[\gamma]$.
Because $N\geq 1$, the polynomial $W_1$ has degree $M\geq 1$ and is
squarefree over $\mathcal M_1$. Thus $W_1$ and $\partial_\gamma W_1$
share no factor of positive degree in $\mathcal M_1[\gamma]$. Using the
Euclidean algorithm, we see that there exist
$A_1,A_2\in\mathcal O_1[\gamma]$ and a nonzero $D\in\mathcal O_1$ such
that
\begin{equation}\label{eq:puiseux_bezout}
 A_1W_1+A_2\partial_\gamma W_1=D(\alpha).
\end{equation}
We choose $\delta_0>0$ so small that $D$ and all coefficients of
$W_0$, $W_1$, $R$, $A_1$ and $A_2$ are holomorphic on
$|\alpha|<\delta_0$, while $D(\alpha)\ne 0$ on the punctured disc
$D^*=\{0<|\alpha|<\delta_0\}$. On $D^*$, the identity
\eqref{eq:puiseux_bezout} together with $W_0=W_1R$ implies that
$W_1(\alpha,\cdot)$ has $M$ simple roots, each of which is also a root
of $W_0(\alpha,\cdot)$.

The roots of the monic polynomial $W_1(\alpha,\cdot)$ remain bounded on
every compact subset of $D^*$, and the implicit function theorem provides $M$ distinct holomorphic root
branches near each point of $D^*$, which exhaust all roots of
$W_1(\alpha,\cdot)$. Since no branch can escape to infinity on a compact subset of
$D^*$, each branch continues analytically along every path in $D^*$.
Analytic continuation once around $0$ permutes the $M$ roots at a base
point in $D^*$. We choose a root belonging to a cycle of length $d\geq 1$ and set
$\alpha=s^d$. As $s$ moves once around $0$ in $0<|s|<\delta_0^{1/d}$,
the point $\alpha=s^d$ winds $d$ times around $0$ in $D^*$, so this root
returns to itself. By analytic continuation, we obtain a single-valued
holomorphic function $\gamma(s)$ on $0<|s|<\delta_0^{1/d}$ with
$W_1(s^d,\gamma(s))=0$, and hence $W_0(s^d,\gamma(s))=0$. Since
$a_j(0)=0$ for each $j$, we have $\sum_{j=1}^N|a_j(s^d)|<1$ for small
$|s|$. For such $s$, we cannot have $|\gamma(s)|\geq 1$. Indeed, if
$|\gamma(s)|\geq 1$, then dividing $W_0(s^d,\gamma(s))=0$ by
$\gamma(s)^{N-1}$, we get $|\gamma(s)|\leq\sum_{j=1}^N|a_j(s^d)|<1$,
from which we reach a contradiction. Thus
$|\gamma(s)|<1$, and $W_0(s^d,\gamma(s))=0$ implies
$|\gamma(s)|^N\leq\sum_{j=1}^N|a_j(s^d)|\to 0$ as $s\to 0$. By
Riemann's removable singularity theorem, $\gamma$ extends
holomorphically across $0$ with $\gamma(0)=0$. In particular, for
small $|s|$, the point $(s^d,\gamma(s))$ lies in the domain where $h$
and $B=\omega W_0$ are defined. Hence $B(s^d,\gamma(s))=0$ near $0$.

The functions $F_1(s)=\gamma(s)$ and $F_2(s)=h(s^d,\gamma(s))$,
together with \eqref{eq:U_imp} and $B(s^d,\gamma(s))=0$, define a
holomorphic curve
\begin{equation}\label{eq:arc_case1}
 y(s)=x+s^de_1+F_1(s)f_1+F_2(s)f_2\in X\cap\mathcal S.
\end{equation}
This curve is nonconstant because its $e_1$-coordinate is $s^d$. By
\eqref{eq:init_dir} and \eqref{eq:slice}, the first nonzero term of
$y(s)-x$ lies in $\C e_1$, so $F_1(s)=O(s^{d+1})$ and $F_2(s)=O(s^{d+1})$.

Suppose that both $F_1$ and $F_2$ vanish identically near $0$. Then from \eqref{eq:arc_case1} we get $y(s)=x+s^d\eta\in X$ for small
$s$. The
polynomials $u-1$ and $G$ then vanish on a neighborhood of $x$ in the
line $x+\C\eta$. Hence $x+\C\eta\subset X$, contradicting
\eqref{eq:real_pt} and \eqref{eq:disjoint_R}.

Otherwise, we set $k=\min\{\ord_0 F_1,\ord_0 F_2\}$, where $\ord_0$
denotes the order of vanishing at $0$ and $\ord_0 0=+\infty$. Then
$d+1\leq k<\infty$. Applying Lemma~\ref{lem:contact} to
\eqref{eq:arc_case1} with $\lambda(s)=s^d$, and using \eqref{eq:frame},
we obtain
\[
 F_1(s)=\eta\cdot\big(y(s)-x\big)=O(s^{2k}).
\]
From this we see that the function $F_2$ must have order $k$, since
$2k>k$. Thus
\begin{equation}\label{eq:F_case1}
 F_1(s)=O(s^{2k}),\qquad F_2(s)=As^k+O(s^{k+1}),\qquad A\ne 0.
\end{equation}

We now perturb the curve \eqref{eq:arc_case1} by the gradient flow.
We define
\begin{equation}\label{eq:ytilde_def}
 \tilde y(s)=\Phi_{s^k}(y(s)).
\end{equation}
Since $\Phi_\tau$ preserves $X$, this is a holomorphic curve in $X$
through $x$ for small $|s|$. Since $(\tau,y)\mapsto\Phi_\tau(y)$ is holomorphic near $(0,x)$ with
$\Phi_0(y)=y$ and $\partial_\tau\Phi_0(y)=g(y)$, using Taylor's theorem
in $\tau$, we get $\Phi_\tau(y)=y+\tau g(y)+O(\tau^2)$ uniformly for
$y$ near $x$. Using $\tau=s^k$ and $y=y(s)$ in \eqref{eq:ytilde_def},
we get
\begin{equation}\label{eq:ytilde_exp}
 \tilde y(s)=y(s)+s^kg(y(s))+O(s^{2k}).
\end{equation}
From \eqref{eq:arc_case1} and \eqref{eq:F_case1}, we have
$y(s)-x=s^d\eta+O(s^k)$. Because $g(y(s))$ is bounded for small $|s|$,
using \eqref{eq:ytilde_exp}, we obtain $\tilde y(s)-x=s^d\eta+O(s^k)$ as
well. Applying Lemma~\ref{lem:contact} to $\tilde y$ with
$\lambda(s)=s^d$, we obtain $\eta\cdot(\tilde y(s)-x)=O(s^{2k})$. On the other hand,
$\eta\cdot(y(s)-x)=F_1(s)=O(s^{2k})$ by \eqref{eq:frame},
\eqref{eq:arc_case1} and \eqref{eq:F_case1}. Subtracting the two estimates, we obtain
$\eta\cdot(\tilde y(s)-y(s))=O(s^{2k})$. Using \eqref{eq:ytilde_exp}, we
get $s^k\,\eta\cdot g(y(s))=O(s^{2k})$. It follows that
\begin{equation}\label{eq:etag}
 \eta\cdot g(y(s))=O(s^k).
\end{equation}

We differentiate $u(y(s))=1$ using \eqref{eq:arc_case1} and $e_1=\eta$
to get
\begin{equation}\label{eq:case1_diff}
 0=g(y(s))\cdot y'(s)
  =ds^{d-1}\eta\cdot g(y(s))+F_1'(s)f_1\cdot g(y(s))
   +F_2'(s)f_2\cdot g(y(s)).
\end{equation}
By \eqref{eq:etag}, the first term on the right of
\eqref{eq:case1_diff} is $O(s^{k+d-1})$. By \eqref{eq:F_case1}, the
second term is $O(s^{2k-1})$. For the third term, we have
$g(y(s))=g(x)+O(s^d)=e_2+O(s^d)$. Using \eqref{eq:frame} and
\eqref{eq:F_case1}, we obtain
\begin{equation}\label{eq:case1_est}
 f_2\cdot g(y(s))=1+O(s^d),\qquad F_2'(s)=kAs^{k-1}+O(s^k).
\end{equation}
Since $d\geq 1$ and $k\geq d+1\geq 2$, we have $k+d-1\geq k$ and
$2k-1\geq k+1$. Substituting \eqref{eq:F_case1}, \eqref{eq:etag} and
\eqref{eq:case1_est} into \eqref{eq:case1_diff}, we obtain
\[
 0=kAs^{k-1}+O(s^k).
\]
Hence $A=0$, contradicting \eqref{eq:F_case1}. This eliminates Case~1.

\medskip
\noindent\emph{Case 2. The vectors $\eta$ and $g(x)$ are parallel.}
We write $g(x)=c\eta$ with $c\in\C\setminus\{0\}$, and we let
$z(\tau)=\Phi_\tau(x)$ be the gradient trajectory in $X$ through $x$. Since $G=0$ on $X$, we
have
\begin{equation}\label{eq:traj}
 z'(\tau)=g(z(\tau)),\qquad z'(\tau)\cdot z'(\tau)=0,\qquad
 z(\tau)-x=c\tau\eta+O(\tau^2).
\end{equation}
Applying Lemma~\ref{lem:contact} to $z(\tau)$ with $\lambda(\tau)=c\tau$
and $k=2$, we obtain $\eta\cdot(z(\tau)-x)=O(\tau^4)$. In particular,
$\eta\cdot z'''(0)=0$, so $z'(0)\cdot z'''(0)=0$. Differentiating the
second identity in \eqref{eq:traj} twice at $\tau=0$, we obtain
\begin{equation}\label{eq:null_accel_step}
 z''(0)\cdot z''(0)+z'(0)\cdot z'''(0)=0.
\end{equation}
Since $z''(0)=H(x)g(x)$ and $z'(0)\cdot z'''(0)=0$, from
\eqref{eq:null_accel_step} we obtain
\begin{equation}\label{eq:null_accel}
 \big(H(x)g(x)\big)\cdot\big(H(x)g(x)\big)=0.
\end{equation}

If $H(x)g(x)=0$, then by \eqref{eq:line_flow} we have
$x+\C g(x)=x+\C\eta\subset X$, contradicting \eqref{eq:real_pt} and
\eqref{eq:disjoint_R}. Therefore $H(x)g(x)\ne 0$. We next check that
$g(x)$ and $H(x)g(x)$ are linearly independent. If $H(x)g(x)=ag(x)$ for
some $a\in\C$, then pairing with $x$ and using \eqref{eq:onX}, we obtain
$0=am$. Hence $a=0$, and we reach a contradiction. Moreover,
$g(x)\cdot H(x)g(x)=q(x)=K(x)G(x)=0$. Using \eqref{eq:eta}, \eqref{eq:null_accel} and $g(x)=c\eta$ with
$c\ne 0$, we can apply Lemma~\ref{lem:frame} with
\begin{equation}\label{eq:frame_case2}
 e_1=\eta,\qquad e_2=H(x)g(x).
\end{equation}
In particular, $n\geq 4$, and we obtain vectors $f_1,f_2\in\C^n$ and
subspaces $V$, $W=\Span_\C\{e_1,e_2\}$ and $E=V^\perp$
satisfying \eqref{eq:frame} and \eqref{eq:split}.

We choose a basis $v_1,\ldots,v_{n-4}$ of $E$ and write
$w=(w_1,\ldots,w_{n-4})\in\C^{n-4}$. When $n=4$, the variables $w$ and
all sums over $j$ are omitted. For $(s,t,w,\xi_1,\xi_2)$ near the
origin, we set
\[
 Z=x+se_1+te_2+\sum_{j=1}^{n-4}w_jv_j+\xi_1f_1+\xi_2f_2
\]
and define
\begin{equation}\label{eq:graph_eq}
 \Psi(s,t,w,\xi_1,\xi_2)=\big(u(Z)-1,\,G(Z)\big).
\end{equation}
Then $\Psi(0)=(0,0)$. Using \eqref{eq:euler}, \eqref{eq:frame_case2},
\eqref{eq:frame} and $g(x)=ce_1$, we compute the Jacobian matrix of
\eqref{eq:graph_eq} with respect to $(\xi_1,\xi_2)$ at $0$ and obtain
\[
 \begin{pmatrix}
  g(x)\cdot f_1 & g(x)\cdot f_2\\
  2H(x)g(x)\cdot f_1 & 2H(x)g(x)\cdot f_2
 \end{pmatrix}
 =\begin{pmatrix} c & 0\\ 0 & 2 \end{pmatrix}.
\]
Since $c\ne 0$, this matrix is invertible. By the holomorphic implicit
function theorem, $X$ is smooth near $x$ and is parametrized near $x$
by a holomorphic map
\begin{equation}\label{eq:graph_case2}
 Y(s,t,w)=x+se_1+te_2+\sum_{j=1}^{n-4}w_jv_j
  +F_1(s,t,w)f_1+F_2(s,t,w)f_2,
\end{equation}
with $F_1(0)=F_2(0)=0$. Differentiating $u(Y)=1$ and $G(Y)=0$ at $0$
and using \eqref{eq:frame}, \eqref{eq:split} and \eqref{eq:frame_case2},
we obtain $DF_1(0)=DF_2(0)=0$.

If $F_1(s,0,0)$ and $F_2(s,0,0)$ both vanish identically near $0$, then
from \eqref{eq:graph_case2} we get $Y(s,0,0)=x+s\eta\in X$ for small $s$.
Since $u-1$ and $G$ are polynomials, the entire line $x+\C\eta$ lies in
$X$, contradicting \eqref{eq:real_pt} and \eqref{eq:disjoint_R}.
Otherwise, we set $k=\min\{\ord_0 F_1(\cdot,0,0),\ord_0 F_2(\cdot,0,0)\}$.
Because $F_i(0)=0$ and $DF_i(0)=0$, we have $2\leq k<\infty$, and
\eqref{eq:graph_case2} implies $Y(s,0,0)-x=s\eta+O(s^k)$. Applying Lemma~\ref{lem:contact} to $s\mapsto Y(s,0,0)$ with
$\lambda(s)=s$ and using \eqref{eq:frame}, we obtain
\[
 F_1(s,0,0)=\eta\cdot\big(Y(s,0,0)-x\big)=O(s^{2k}).
\]
It follows that the order of $F_2(\cdot,0,0)$ must be $k$, so
\begin{equation}\label{eq:F_case2}
 F_1(s,0,0)=O(s^{2k}),\qquad
 F_2(s,0,0)=As^k+O(s^{k+1}),\qquad A\ne 0.
\end{equation}

Next we estimate $F_{1,t}$ and $F_{1,w_j}$ along $t=w=0$. Since
$DF_i(0)=0$, we have $F_{i,t}(s,0,0)=O(s)$. By Taylor's theorem in $t$,
uniformly for small $s$, we obtain for $i=1,2$ that
\begin{equation}\label{eq:F1t_step}
 F_i(s,s^k,0)=F_i(s,0,0)+s^k F_{i,t}(s,0,0)+O(s^{2k}).
\end{equation}
Using \eqref{eq:F_case2} in \eqref{eq:F1t_step}, we get
$F_i(s,s^k,0)=O(s^k)$ for $i=1,2$. From \eqref{eq:graph_case2}, it
follows that $Y(s,s^k,0)-x=s\eta+O(s^k)$. We now apply
Lemma~\ref{lem:contact} to $s\mapsto Y(s,s^k,0)$ with $\lambda(s)=s$ and
use \eqref{eq:frame} to get
$F_1(s,s^k,0)=\eta\cdot(Y(s,s^k,0)-x)=O(s^{2k})$. Using this together
with \eqref{eq:F_case2} and \eqref{eq:F1t_step} for $i=1$, we get
$s^k F_{1,t}(s,0,0)=O(s^{2k})$. It follows that $F_{1,t}(s,0,0)=O(s^k)$.
Repeating the exact same argument with $Y(s,0,s^k\mathbf e_j)$, where
$\mathbf e_j$ is the $j$th standard basis vector of $\C^{n-4}$, we
obtain
\begin{equation}\label{eq:F1_derivs}
 F_{1,t}(s,0,0)=O(s^k),\qquad F_{1,w_j}(s,0,0)=O(s^k)
 \qquad (1\leq j\leq n-4).
\end{equation}

Since $\Phi_\tau$ preserves $X$ and $X$ is smooth near $x$, the vector
$g(Y)$ is tangent to the graph \eqref{eq:graph_case2}. Thus we can
write
\begin{equation}\label{eq:g_tangent}
 g(Y)=\mu Y_s+\nu Y_t+\sum_{j=1}^{n-4}\beta_j Y_{w_j}
\end{equation}
for scalar functions $\mu,\nu,\beta_j$ defined near $0$. Differentiating
\eqref{eq:graph_case2}, we obtain
\begin{equation}\label{eq:Y_derivs}
\begin{aligned}
 Y_s&=e_1+F_{1,s}f_1+F_{2,s}f_2,\qquad
 Y_t=e_2+F_{1,t}f_1+F_{2,t}f_2,\\
 Y_{w_j}&=v_j+F_{1,w_j}f_1+F_{2,w_j}f_2\qquad (1\leq j\leq n-4).
\end{aligned}
\end{equation}
By \eqref{eq:split}, the vectors $e_1,e_2,v_1,\ldots,v_{n-4},f_1,f_2$
form a basis of $\C^n$. Inserting \eqref{eq:Y_derivs} into
\eqref{eq:g_tangent} shows that $\mu,\nu,\beta_1,\ldots,\beta_{n-4}$ are
the coordinates of $g(Y)$ along $e_1,e_2,v_1,\ldots,v_{n-4}$ in this
basis. Because $g(Y)$ is holomorphic near $0$, so are $\mu,\nu$ and
$\beta_j$. Since $Y(0)=x$ and $g(x)=ce_1$, we have $\mu(0)=c$,
$\nu(0)=0$ and $\beta_j(0)=0$.

Pairing \eqref{eq:g_tangent} with $f_2$ and using \eqref{eq:frame},
\eqref{eq:split} and \eqref{eq:Y_derivs}, we obtain $\nu=f_2\cdot g(Y)$.
Since $DF_1(0)=DF_2(0)=0$, from \eqref{eq:Y_derivs} we have
$Y_s(0)=e_1=\eta=g(x)/c$. Differentiating $\nu(s,0,0)=f_2\cdot g(Y(s,0,0))$
at $s=0$ and using \eqref{eq:frame_case2} and \eqref{eq:frame}, we obtain
\begin{equation}\label{eq:nu_s}
 \nu_s(0)=f_2\cdot H(x)\eta=\frac1c f_2\cdot H(x)g(x)
  =\frac1c f_2\cdot e_2=\frac1c.
\end{equation}
Using $\mu(0)=c$, $\nu(0)=0$, $\beta_j(0)=0$ and \eqref{eq:nu_s}, we
obtain along $t=w=0$ that
\begin{equation}\label{eq:coeff_orders}
 \mu(s,0,0)=O(1),\qquad \nu(s,0,0)=\frac{s}{c}+O(s^2),\qquad
 \beta_j(s,0,0)=O(s).
\end{equation}

Finally, combining \eqref{eq:Y_derivs} with \eqref{eq:frame} and
\eqref{eq:split}, we obtain
\begin{equation}\label{eq:Ys_pairings}
 Y_s\cdot Y_s=2F_{1,s},\qquad Y_s\cdot Y_t=F_{1,t}+F_{2,s},\qquad
 Y_s\cdot Y_{w_j}=F_{1,w_j}.
\end{equation}
Differentiating $u(Y)=1$ with respect to $s$, we get $g(Y)\cdot Y_s=0$.
Pairing \eqref{eq:g_tangent} with $Y_s$ and using
\eqref{eq:Ys_pairings}, we obtain
\begin{equation}\label{eq:case2_eq}
 0=2\mu F_{1,s}+\nu(F_{1,t}+F_{2,s})
   +\sum_{j=1}^{n-4}\beta_j F_{1,w_j}.
\end{equation}
We evaluate \eqref{eq:case2_eq} along $t=w=0$. From \eqref{eq:F_case2}, we
have $F_{1,s}=O(s^{2k-1})$ and $F_{2,s}=kAs^{k-1}+O(s^k)$. Combining
this with \eqref{eq:F1_derivs} and \eqref{eq:coeff_orders}, we obtain
\begin{equation}\label{eq:case2_orders}
\begin{aligned}
 2\mu F_{1,s}&=O(s^{2k-1}),\\
 \nu(F_{1,t}+F_{2,s})&=\frac{kA}{c}s^k+O(s^{k+1}),\\
 \beta_j F_{1,w_j}&=O(s^{k+1})\qquad (1\leq j\leq n-4).
\end{aligned}
\end{equation}
In particular, none of the extra tangent directions $w_j$ contributes
at order $s^k$. Since $k\geq 2$, we have $2k-1\geq k+1$. Using \eqref{eq:case2_orders}
in \eqref{eq:case2_eq}, we get
\[
 0=\frac{kA}{c}s^k+O(s^{k+1}).
\]
Hence $A=0$, which contradicts \eqref{eq:F_case2}. This rules out
Case~2 and proves that $X=\varnothing$.
\end{proof}

\section{Multiplicity of the factors of \texorpdfstring{$G$}{G} and proof of Theorem~\ref{thm:main}}\label{sec:factors}

In this section, we first explain how to pass from the zeros of $G$ to
its irreducible factors. To this end, we need the following lemma.

\begin{lemma}\label{lem:point}
Let $f,B\in\C[x_1,\ldots,x_n]$. If $f$ is irreducible and $f\nmid B$,
then there exists $a\in\C^n$ such that
\[
 f(a)=0,\qquad \nabla f(a)\ne 0,\qquad B(a)\ne 0.
\]
\end{lemma}

\begin{proof}
We set $d=\deg f\geq 1$ and let $f_d$ be the homogeneous part of $f$ of
degree $d$. We choose a basis of $\C^n$ whose last vector $v$ satisfies
$f_d(v)\ne 0$, and we write the resulting coordinates as $x=(x',t)$ with
$x'=(x_1,\ldots,x_{n-1})$ and $t=x_n$. Then $f$ has leading
$t$-coefficient $f_d(v)$. Dividing $f$ by $f_d(v)$ preserves both the
hypotheses and the conclusion, so we may assume that $f$ is a monic
polynomial of degree $d$ in $t$.

Over the field $\C(x')$ of rational functions in $x'$, the polynomial
$f\in\C(x')[t]$ remains irreducible. Indeed, suppose that $f$ factors
into two polynomials of positive $t$-degree in $\C(x')[t]$. Then it
simplifies to $D(x')f=UV$ with $0\ne D\in\C[x']$ and $U,V\in\C[x',t]$.
By unique factorization in $\C[x',t]$, the polynomial $f$ must divide
$U$ or $V$, which contradicts their smaller $t$-degrees. Moreover,
because $f$ is monic, division by $f$ produces the same remainder in
$\C[x',t]$ and in $\C(x')[t]$, so $f$ still does not divide $B$ in
$\C(x')[t]$. Since $\partial_t f$ is nonzero and has degree less than
$d$ in $t$, the polynomials $f$ and $B\partial_t f$ have no common
factor of positive degree in $\C(x')[t]$.

It follows that there exist
$R,S\in\C[x',t]$ and a nonzero polynomial $D\in\C[x']$ such that
\begin{equation}\label{eq:point_bezout}
 Rf+SB\partial_t f=D(x').
\end{equation}
Since $D\not\equiv 0$, there exists $a'\in\C^{n-1}$ with $D(a')\ne 0$. Because
$f(a',t)$ is monic of degree $d\geq 1$, it has a root $a_n\in\C$. The
point $a=(a',a_n)$ satisfies $f(a)=0$, and from \eqref{eq:point_bezout}
we obtain $S(a)B(a)\partial_t f(a)=D(a')\ne 0$, so $B(a)\ne 0$ and
$\nabla f(a)\ne 0$.
\end{proof}

Suppose now that $u$ satisfies the hypotheses of Theorem~\ref{thm:main},
with $G\mid q$. Then $u$ vanishes at every $x\in\C^n$ with $G(x)=0$.
Otherwise, choosing $\lambda\in\C$ with $\lambda^m u(x)=1$ would place
$\lambda x$ in $X$ by homogeneity, contradicting
Proposition~\ref{prop:empty}. Consequently, every irreducible factor $f$
of $G$ divides $u$, for if $f\nmid u$, then Lemma~\ref{lem:point} with
$B=u$ would supply a point $a\in\C^n$ where $G(a)=0$ and $u(a)\ne 0$.

Next we find the multiplicity in $G$ of each irreducible factor of $u$. We call an irreducible polynomial $f\in\C[x_1,\ldots,x_n]$
\emph{characteristic} if $f\mid\nabla f\cdot\nabla f$, and
\emph{noncharacteristic} otherwise. The next lemma does not require
homogeneity or the assumption $G\mid q$.

\begin{lemma}\label{lem:factor}
Let $u\in\R[x_1,\ldots,x_n]$ be nonconstant. Suppose that $f$ is an
irreducible factor of $u$ over $\C$ of multiplicity $j\geq 1$.
Then the multiplicity of $f$ in $G=\nabla u\cdot\nabla u$ is $2j-1$
if $f$ is characteristic and $2j-2$ otherwise.
\end{lemma}

\begin{proof}
We write $u=f^j V$, where $f\nmid V$. Since
$\nabla u=f^{j-1}(jV\nabla f+f\nabla V)$, we have
\begin{equation}\label{eq:exp}
 G=f^{2j-2}\big(j^2 V^2\nabla f\cdot\nabla f
       +2jfV\nabla f\cdot\nabla V+f^2\nabla V\cdot\nabla V\big).
\end{equation}
If $f$ is noncharacteristic, the first term in parentheses is not
divisible by $f$ and the other two are. Hence $f$ has multiplicity
$2j-2$ in $G$.

Suppose that $f$ is characteristic. We write $\nabla f\cdot\nabla f=fh$.
Then $f^{2j-1}\mid G$ by \eqref{eq:exp}. Suppose, to the contrary,
that $f^{2j}\mid G$. Dividing \eqref{eq:exp} by $f^{2j-1}$ shows that
$f$ divides $jV(jVh+2\nabla f\cdot\nabla V)$. Since $f$ is irreducible
and $f\nmid V$, we have
\begin{equation}\label{eq:cancel}
 jVh+2\nabla f\cdot\nabla V=0\qquad\text{on }\{f=0\}.
\end{equation}

We fix any $a$ with $f(a)=0$, $v=\nabla f(a)\ne 0$ and $V(a)\ne 0$.
Such points exist by Lemma~\ref{lem:point}. We claim that the line
$Z(t)=a+tv$ lies in $\{f=0\}$ and that $\nabla f(Z(t))$ is a
multiple of $v$ for every $t\in\C$.

To see this, we let $\gamma$ solve $\gamma'=\nabla f(\gamma)$ with
$\gamma(0)=a$. Since $(f\circ\gamma)'=(h\circ\gamma)(f\circ\gamma)$,
we have $f(\gamma(s))=0$ for small $s$. Differentiating
$\nabla f\cdot\nabla f=fh$, we obtain
\begin{equation}\label{eq:accel}
 2D^2f\,\nabla f=h\nabla f+f\nabla h.
\end{equation}
Evaluating \eqref{eq:accel} along $\gamma$ and using $f(\gamma(s))=0$,
we get
\begin{equation}\label{eq:gamma_ode}
 2\gamma''(s)=h(\gamma(s))\gamma'(s).
\end{equation}
From \eqref{eq:gamma_ode}, we see that every component of $\gamma'$
satisfies the same scalar linear equation $2w'(s)=h(\gamma(s))w(s)$,
with initial value $\gamma'(0)=v$. We let $\beta$ solve $2w'(s)=h(\gamma(s))w(s)$ with $\beta(0)=1$. By
uniqueness, we obtain $\gamma'(s)=\beta(s)v$. Integrating with
$\gamma(0)=a$, we get $\gamma(s)=a+\alpha(s)v$, where $\alpha(0)=0$ and
$\alpha'(0)=1$. By the inverse function theorem, $\alpha$ maps a
neighborhood of $0$ onto a neighborhood of $0$. Hence for $t=\alpha(s)$
near $0$, we have $Z(t)=\gamma(s)$, so $f(Z(t))=0$ and
$\nabla f(Z(t))=\gamma'(s)=\alpha'(s)v$. Choosing an index $k$ with
$v_k\ne 0$ and defining the polynomial $b(t)=\partial_k f(Z(t))/v_k$, we
have $b(0)=1$, and for small $t\in\C$,
\begin{equation}\label{eq:line_id}
 f(Z(t))=0,\qquad \nabla f(Z(t))=b(t)v.
\end{equation}
Both identities in \eqref{eq:line_id} are polynomial in $t$, so they
hold for all $t\in\C$. Differentiating the second equation in \eqref{eq:line_id}, we get
$D^2f(Z(t))v=b'(t)v$. Using \eqref{eq:line_id} in \eqref{eq:accel} at
$Z(t)$, we obtain $2b(t)b'(t)v=h(Z(t))b(t)v$. Since $v\ne 0$ and
$b(0)=1$, it follows that $2b'=h\circ Z$.

We set $V_0(t)=V(Z(t))$. Then $V_0'(t)=v\cdot\nabla V(Z(t))$, and using
\eqref{eq:line_id}, we get $\nabla f(Z(t))\cdot\nabla V(Z(t))=b(t)V_0'(t)$.
Evaluating \eqref{eq:cancel} at $Z(t)$ and using $2b'=h\circ Z$, we
obtain
\begin{equation}\label{eq:bV_ode}
 jb'V_0+bV_0'=0.
\end{equation}
From \eqref{eq:bV_ode}, it follows that $(b^jV_0)'=0$, and therefore
$b^jV_0=b(0)^jV_0(0)=V(a)\ne 0$. Since a product of polynomials equals a
nonzero constant only when each factor is constant, it follows that
$b=1$, $V_0=V(a)$, and $h(a)=2b'(0)=0$.

Since this holds for every $a\in\C^n$ with $f(a)=0$, $\nabla f(a)\ne 0$,
and $V(a)\ne 0$, Lemma~\ref{lem:point} applied to $B=Vh$ forces
$f\mid Vh$, and since $f\nmid V$, we obtain $f\mid h$. If $h\ne 0$, then
$f\mid h$ implies $\deg h\geq\deg f$, whereas $fh=\nabla f\cdot\nabla f$
implies $\deg h\leq\deg f-2$, from which we reach a contradiction. Therefore $h=0$, and
$\nabla f\cdot\nabla f=0$ identically.

To use that $u$ has real coefficients, we form the polynomial $\bar f$
by conjugating the coefficients of $f$. If $\bar f$ is a scalar multiple of $f$, then dividing $f$ by a nonzero
coefficient makes all its coefficients real. On $\R^n$, we then have
$|\nabla f|^2=\nabla f\cdot\nabla f=0$. Thus $f$ is constant, and we
reach a contradiction.

Otherwise, $f$ and $\bar f$ are relatively prime. Since $\bar u=u=f^jV$,
we must have $\bar f\mid V$. Along each line $Z(t)=a+tv$ above,
$V(Z(t))$ is a nonzero constant, so its polynomial factor $\bar f(Z(t))$
is also constant. Differentiating at $t=0$, we obtain
$\nabla f(a)\cdot\nabla\bar f(a)=0$. Applying Lemma~\ref{lem:point} to
$B=V(\nabla f\cdot\nabla\bar f)$ and using $f\nmid V$, we obtain
$f\mid\nabla f\cdot\nabla\bar f$. By conjugating coefficients, we also
obtain $\bar f\mid\nabla f\cdot\nabla\bar f$. Since $f$ and $\bar f$ are
relatively prime, it follows that
\begin{equation}\label{eq:ffbar_div}
 f\bar f\mid\nabla f\cdot\nabla\bar f.
\end{equation}
The left-hand side of \eqref{eq:ffbar_div} has degree $2\deg f$, while
the right-hand side has degree at most $2\deg f-2$ unless it vanishes
identically. Thus $\nabla f\cdot\nabla\bar f=0$. For $x\in\R^n$, we obtain
\[
 0=\nabla f(x)\cdot\nabla\bar f(x)=\sum_{k=1}^n|\partial_k f(x)|^2.
\]
Again, $f$ is constant and we reach a contradiction.
\end{proof}

\begin{proof}[Proof of Theorem~\ref{thm:main}]
We first assume that $G\mid q$ and factor $u$ over $\C$ as
\begin{equation}\label{eq:u_factor}
 u=c\prod_f f^{j_f},
\end{equation}
keeping one representative of each irreducible factor up to nonzero
scalar multiples. Every factor $f$ in \eqref{eq:u_factor} is
homogeneous, because in any product of nonzero polynomials both the
lowest and highest degrees of the nonzero homogeneous parts add, and for
$u$ those two degrees agree.

As shown above, every irreducible factor of $G$ divides $u$. Since $u$
is real and nonconstant, $G$ is nonzero and has degree $2m-2$. Using
Lemma~\ref{lem:factor}, we obtain
\begin{equation}\label{eq:degG}
 \deg G=\sum_{f\ \text{characteristic}}(2j_f-1)\deg f
       +\sum_{f\ \text{noncharacteristic}}(2j_f-2)\deg f.
\end{equation}
From \eqref{eq:u_factor}, we also have $2\deg u=\sum_f 2j_f\deg f$.
Subtracting \eqref{eq:degG} from $2\deg u$, we obtain
\begin{equation}\label{eq:count}
 2=\sum_{f\ \text{characteristic}}\deg f
   +2\sum_{f\ \text{noncharacteristic}}\deg f.
\end{equation}
Because every $\deg f$ is a positive integer, from \eqref{eq:count} we
can only have three possibilities.

\begin{enumerate}[label=(\arabic*)]
\item \emph{One noncharacteristic linear factor.}
Then $u=cf^m$. Since $u$ is real, $\bar f$ is a scalar multiple of $f$.
By rescaling $f$, we obtain $f(x)=\alpha\cdot x$ with
$\alpha\in\R^n\setminus\{0\}$. After an orthogonal change of coordinates,
we have $f(x)=|\alpha|x_1$ and $u(x)=Ax_1^m$ for some
$A\in\R\setminus\{0\}$.

\item \emph{One characteristic quadratic factor.}
In this case $m$ is even and $u=cf^{m/2}$. As in (1), we may rescale
$f$ to have real coefficients and write $f(x)=x^T Mx$ for a nonzero real
symmetric matrix $M$. Then $\nabla f\cdot\nabla f=4x^TM^2x$. Since
$f\mid\nabla f\cdot\nabla f$, there is a real constant $h$ such that
$4M^2=hM$. Because $M\ne 0$ is real symmetric, we have $h\ne 0$, and
every nonzero eigenvalue of $M$ equals $h/4$. After diagonalizing $M$ by
an orthogonal change of coordinates, we obtain
\[
 f(x)=\tfrac h4(x_1^2+\cdots+x_r^2),
 \qquad r=\rank M.
\]
A sum of one or two squares factors over $\C$, so irreducibility of $f$
forces $r\geq 3$. Thus we obtain the second form in \eqref{eq:list} with
$r\geq 3$.

\item \emph{Two distinct characteristic linear factors.}
In this case $u=cf_1^{j_1}f_2^{j_2}$. For the linear form $f_1$, the
constant $\nabla f_1\cdot\nabla f_1$ is divisible by $f_1$ and hence
vanishes. Therefore $f_1$ cannot be scaled to be real, so $\bar f_1$ is
not a multiple of $f_1$. Since $u$ is real, we may take $f_2=\bar f_1$
and $j_1=j_2=m/2$. Writing $f_1(x)=(b+id)\cdot x$ with $b,d\in\R^n$, we
find
\[
 0=\nabla f_1\cdot\nabla f_1=|b|^2-|d|^2+2i\,b\cdot d.
\]
Thus $b$ and $d$ are orthogonal and have the same positive length.
Choosing the first two coordinate axes along $b$ and $d$, we obtain
$f_1\bar f_1=|b|^2(x_1^2+x_2^2)$, which is the case $r=2$ in
\eqref{eq:list}.
\end{enumerate}

Conversely, suppose that $u$ has one of the forms in \eqref{eq:list}.
Orthogonal coordinate changes preserve the condition $G\mid q$. We set
$r=1$ in the first case, write $x'=(x_1,\ldots,x_r,0,\ldots,0)$, and
define
\[
 W(x)=
 \begin{cases}
 x_1^{m-2},&r=1,\\
 (x_1^2+\cdots+x_r^2)^{(m-2)/2},&2\leq r\leq n.
 \end{cases}
\]
In both cases $g=AmW x'$. Both $W$ and $G$ depend only on
$x_1,\ldots,x_r$, and they are homogeneous of degrees $m-2$ and $2m-2$,
respectively. By Euler's identity,
\begin{equation}\label{eq:direct}
 \begin{aligned}
 q&=\tfrac12 g\cdot\nabla G
   =\tfrac12 AmW\,x'\cdot\nabla G=Am(m-1)WG,\\
 \Delta u&=\dv g=Am(rW+x'\cdot\nabla W)=Am(m+r-2)W.
 \end{aligned}
\end{equation}
In particular, $G\mid q$.
\end{proof}

\begin{remark}\label{rem:distance}
Let $L=\{x\in\R^n:\nabla u(x)=0\}$ be the critical set of a polynomial
$u$ as in \eqref{eq:list}. In the coordinates above,
$L=\{x_1=\cdots=x_r=0\}$, with $r=1$ in the first case. Since
$u=AW|x'|^2$ and $g=AmW x'$, we have
\begin{equation}\label{eq:dist_id}
 m^2u(x)^2=G(x)\dist(x,L)^2,\qquad
 \dist(x,L)^2=x_1^2+\cdots+x_r^2.
\end{equation}
By \eqref{eq:dist_id}, the quotient $m^2u^2/G$ extends from
$\R^n\setminus L$ to the quadratic form $\dist(x,L)^2$, whose rank $r$
is the codimension of $L$. For $r=1$, each nonempty level set $\{u=c\}$
with $c\ne 0$ consists of one or two parallel hyperplanes. For $r\geq 2$,
it consists of all points at a fixed positive distance from $L$. Since
$g=AmW x'$ is a multiple of $x'$, every nonconstant solution of
$\gamma'=\nabla u(\gamma)$ lies on a straight line perpendicular to $L$.
\end{remark}

\section{Proofs of the corollaries and further consequences}\label{sec:corollaries}

\begin{proof}[Proof of Corollary~\ref{cor:p}]
By Section~\ref{sec:intro}, every nonconstant polynomial that is
$p$-harmonic on a nonempty open set satisfies \eqref{eq:p} on $\R^n$.
Constant polynomials also satisfy \eqref{eq:p}. It therefore suffices to
show that every real polynomial solution of \eqref{eq:p} is affine.

Suppose $u$ solves \eqref{eq:p} and has degree $m\geq 2$. We write
$u=u_0+\cdots+u_m$, where $u_j$ is homogeneous of degree $j$ and
$u_m\not\equiv 0$. Up to a constant, each term of $F_p(u)$ is a product
of two first derivatives and one second derivative of $u$. When these
derivatives act on $u_i,u_j,u_k$, any nonzero product has degree
\begin{equation}\label{eq:deg_Fp}
 (i-1)+(j-1)+(k-2)=i+j+k-4\leq 3m-4.
\end{equation}
Equality in \eqref{eq:deg_Fp} holds only when $i=j=k=m$. Hence the
homogeneous part of $F_p(u)$ of degree $3m-4$ is $F_p(u_m)$. It follows that
$F_p(u_m)=0$.

Since $p\ne 2$, $G(u_m)$ divides $q(u_m)$. By Theorem~\ref{thm:main},
after an orthogonal change of coordinates $u_m$ has one of the forms
in \eqref{eq:list}. With $r$ and $W$ as in the proof of Theorem~\ref{thm:main}, from
\eqref{eq:direct} we obtain
\begin{equation}\label{eq:radial}
 \begin{aligned}
 F_p(u_m)
 &=AmW G(u_m)\big[(m+r-2)+(p-2)(m-1)\big]\\
 &=AmW G(u_m)\big[r-1+(p-1)(m-1)\big].
 \end{aligned}
\end{equation}
The expression in brackets is positive since $r\geq 1$, $m\geq 2$
and $p>1$. Moreover, $A\ne 0$ and neither $W$ nor $G(u_m)$ vanishes
identically. This contradicts $F_p(u_m)=0$.
\end{proof}

\begin{proof}[Proof of Corollary~\ref{cor:analytic}]
Suppose that $u\in C^\infty(\Omega)$ is $p$-harmonic with
$\nabla u(x_0)=0$, and suppose that $u-u(x_0)$ vanishes to finite order
$m$ at $x_0$. Then $m\geq 2$, because $\nabla u(x_0)=0$. We denote by
$P_m$ the first nonzero term in the Taylor expansion of
$u(x_0+x)-u(x_0)$. Since the rescaling argument after \eqref{eq:rescale}
uses only Taylor's theorem and the weak form of \eqref{eq:plap}, it
applies to $u$ and implies that $P_m$ is $p$-harmonic in $\R^n$,
contradicting Corollary~\ref{cor:p}. Hence $u-u(x_0)$ vanishes to infinite order at $x_0$.

If $u$ is real analytic, then from its Taylor series at $x_0$ we get
$u=u(x_0)$ near $x_0$. Since $\Omega$ is connected, it follows from the
identity theorem for real analytic functions that $u=u(x_0)$ on $\Omega$.
\end{proof}

\begin{proof}[Verification of Remark~\ref{rem:sharpness}]
For (a), we take $u=x_1x_2$. Then $\Delta u=0$, $G=x_1^2+x_2^2$, and
$q=2x_1x_2$. Because $G$ and $q$ have the same degree and are not
proportional, we have $G\nmid q$.

For (b) and (c), the computation in \eqref{eq:radial} holds for either
polynomial $u$ in \eqref{eq:list} and for any real $p$. Since $A\ne 0$ and
neither $W$ nor $G(u)$ vanishes identically, $F_p(u)=0$ if and only if
$r-1+(p-1)(m-1)=0$, that is, $p=1-(r-1)/(m-1)$. Hence $p=1$ for $r=1$ and $p<1$ for $r\geq 2$.

For (d), we set $\ell=x_1+i x_2$ and $\phi(t)=t^{m-1}$, so
$u=\phi(\ell)x_3$. Its gradient is
\begin{equation}\label{eq:rem_d_g}
 g=\big(\phi'(\ell)x_3,\,i\phi'(\ell)x_3,\,\phi(\ell),\,0,\ldots,0\big).
\end{equation}
Since $1+i^2=0$, from \eqref{eq:rem_d_g} we obtain
$G=\phi(\ell)^2=\ell^{2m-2}$,
$\Delta u=(1+i^2)\phi''(\ell)x_3=0$, and $g_1+ig_2=0$. Hence
\[
 q=\tfrac12 g\cdot\nabla G
   =\phi(\ell)\phi'(\ell)(g_1+i g_2)=0.
\]
\end{proof}

\subsection*{The first nonzero Taylor term at a critical point}

We can make the observation that Theorem~\ref{thm:main} does not require
$u$ to be $p$-harmonic. Where
$\nabla u\ne 0$, the normalized infinity Laplacian of $u$ is
\begin{equation}\label{eq:inf_lap}
 \Delta_\infty^N u=\frac{q(u)}{G(u)}
 =\frac{\nabla u\cdot D^2u\,\nabla u}{|\nabla u|^2}.
\end{equation}

\begin{corollary}\label{cor:taylor}
Let $n,m\geq 2$ and let $u$ be a real $C^m$ function near
$x_0\in\R^n$. Suppose that the first nonzero term in the Taylor expansion
of $u(x_0+x)-u(x_0)$ is a homogeneous polynomial $P_m$ of degree $m$.
If there is a real polynomial $T$ of degree at most $m-2$ such that
\[
 \Delta_\infty^N u(x_0+x)=T(x)+o(|x|^{m-2})
\]
as $x\to 0$ through points for which $\nabla u(x_0+x)\ne 0$,
then $q(P_m)=T G(P_m)$. In particular, after an orthogonal change of coordinates, $P_m$ has one
of the forms in \eqref{eq:list}.
\end{corollary}

The assumption in Corollary~\ref{cor:taylor} holds if $\Delta_\infty^N u$
extends to a $C^{m-2}$ function near $x_0$. In this case, we take $T$ to
be its Taylor polynomial at $x_0$, written in the variable $x$. For
$m=2$, we only need the quotient to have a limit at $x_0$.

\begin{proof}
We fix $y\in\R^n$ with $\nabla P_m(y)\ne 0$. Using Taylor's theorem, we
obtain as $t\downarrow 0$ that
\begin{equation}\label{eq:taylor_derivs}
\begin{aligned}
 \nabla u(x_0+ty)&=t^{m-1}\big(\nabla P_m(y)+o(1)\big),\\
 D^2u(x_0+ty)&=t^{m-2}\big(D^2P_m(y)+o(1)\big).
\end{aligned}
\end{equation}
Thus $\nabla u(x_0+ty)\ne 0$ for small $t>0$. Using \eqref{eq:inf_lap},
\eqref{eq:taylor_derivs} and our assumption on $\Delta_\infty^N u$, we
get
\begin{equation}\label{eq:taylor_lim}
 \lim_{t\downarrow 0}\frac{T(ty)}{t^{m-2}}
 =\lim_{t\downarrow 0}\frac{\Delta_\infty^N u(x_0+ty)}{t^{m-2}}
 =\frac{q(P_m)(y)}{G(P_m)(y)}.
\end{equation}
We write $T=\sum_{j=0}^{m-2}T_j$, where each $T_j$ is homogeneous of
degree $j$. Then $T(ty)/t^{m-2}=\sum_{j=0}^{m-2}t^{j-(m-2)}T_j(y)$.
As the limit in \eqref{eq:taylor_lim} is finite, we must have
$T_j(y)=0$ for every $j<m-2$. Thus the limit equals $T_{m-2}(y)=T(y)$,
and it follows that $q(P_m)(y)=T(y)G(P_m)(y)$. Because $P_m$ is nonzero of degree
$m\geq 2$, the set $\{y\in\R^n:\nabla P_m(y)\ne 0\}$ is nonempty and
open. As both sides of $q(P_m)=TG(P_m)$ are polynomials, the identity
holds on all of $\R^n$, and from Theorem~\ref{thm:main} we obtain the forms in
\eqref{eq:list}.
\end{proof}

Corollary~\ref{cor:taylor} restricts only the first nonzero Taylor term
$P_m$, and says nothing if $u-u(x_0)$ vanishes to infinite order.
Conversely, having $P_m$ in \eqref{eq:list} does not imply that
$\Delta_\infty^N u$ extends continuously to $x_0$. For instance,
$u(x,y)=x^2+y^4$ has $P_2(x,y)=x^2$, yet $\Delta_\infty^N u$ equals $2$
on the punctured $x$-axis and $12y^2$ on the punctured $y$-axis.

\begin{example}\label{ex:eikonal}
Let $P$ be a real homogeneous polynomial of degree $m\geq 2$ in $\R^n$,
$n\geq 2$, satisfying the eikonal equation
\begin{equation}\label{eq:eikonal}
 G(P)(x)=m^2|x|^{2m-2}.
\end{equation}
Such polynomials were classified by Tkachev \cite{TkachevEikonal}.
From \eqref{eq:eikonal}, together with $2q(P)=\nabla P\cdot\nabla G(P)$
and Euler's identity $x\cdot\nabla P=mP$, we compute directly that
\begin{equation}\label{eq:eikonal_inf}
 \Delta_\infty^N P(x)=m(m-1)\frac{P(x)}{|x|^2},\qquad x\ne 0.
\end{equation}
Suppose that $\Delta_\infty^N P$ admits the polynomial approximation in
Corollary~\ref{cor:taylor} at the origin. Then applying
Corollary~\ref{cor:taylor} with $P_m=P$, we see that $P$ has one of the
forms in \eqref{eq:list} after an orthogonal change of coordinates.
Because $\nabla P$ vanishes only at $0$, we must have $r=n$ and $m$
even. Using \eqref{eq:eikonal}, we obtain $P(x)=\pm |x|^m$. Conversely,
for both polynomials the quotient extends to a polynomial.

For $m\geq 3$, even a $C^{m-3,1}$ extension does not necessarily imply
the conclusion of Corollary~\ref{cor:taylor}. Here $C^{k,1}$ denotes the
space of $C^k$ functions whose derivatives of order $k$ are Lipschitz
continuous. In particular, $C^{0,1}$ is the space of Lipschitz
functions.

To see this, we set $z=x+iy$ and take $P(x,y)=\Real(z^m)$ in the plane.
Its two partial derivatives are $m\Real(z^{m-1})$ and
$-m\operatorname{Im}(z^{m-1})$, so $P$ satisfies \eqref{eq:eikonal}. Using \eqref{eq:eikonal_inf} in polar coordinates $x=s\cos\theta$,
$y=s\sin\theta$, $s>0$, we obtain
\[
 \Delta_\infty^N P=m(m-1)s^{m-2}\cos(m\theta).
\]
For $m=2$ there is no limit at $0$. For $m\geq 3$, we extend
$\Delta_\infty^N P$ by zero at the origin. Each derivative of order $j$ off
the origin is homogeneous of degree $m-2-j$ and bounded on the unit
circle. For $j\leq m-3$ these derivatives tend to zero. Because
$m-2-j\geq 2$ for $j<m-3$, successive difference quotients at the origin
vanish in the limit, so all derivatives of order at most $m-3$ exist and
vanish at the origin.

The derivatives of order $m-2$ are bounded off the origin. We use the
mean value theorem on any line segment missing the origin, and then we
get a uniform Lipschitz bound for each derivative of order $m-3$ on that
segment. If the segment contains the origin, we split the segment at the
origin and use continuity. It follows from this that we have the same
bound on the whole segment. Thus the extension belongs to $C^{m-3,1}$.
Since $P$ is not constant on the unit circle, it follows that the
polynomial approximation in Corollary~\ref{cor:taylor} fails.
\end{example}

\section{Radial symmetry and the \texorpdfstring{$p$}{p}-Poisson equation}\label{avybc:sec}

In this section, we prove Theorems~\ref{avybc:thmb} and~\ref{avybc:thmc}.
Recall from Sections~\ref{sec:intro} and~\ref{sec:rho} that for a real
polynomial $v$, we extend the dot product to $\C^n$ by bilinearity and
write
\[
 G(v)=\nabla v\cdot\nabla v,\qquad
 q(v)=\nabla v\cdot D^2v\,\nabla v
     =\tfrac12\nabla v\cdot\nabla G(v).
\]
On $\R^n$, we have $G(v)=|\nabla v|^2$.

The main step in applying Theorem~\ref{avybc:thmb} to
\eqref{avybc:problem} is to show that the highest homogeneous term of $u$
involves all $n$ variables. For this, we study the set where $u$ attains
its maximum. We use the same scaling calculation twice, first as
$t\to\infty$ for Theorem~\ref{avybc:thmb}, and then as $t\downarrow 0$
near this maximum set for Theorem~\ref{avybc:thmc}.

To this end, we work in two coordinate settings. The first setting, used
for Theorem~\ref{avybc:thmb}, consists of the standard Euclidean
coordinates $X=z\in\R^n$. The second setting is used for
Theorem~\ref{avybc:thmc}. For an open set $U_0\subset\R^{n-r}$, we let
$\sigma(y)$ parametrize a small open subset of a smooth submanifold of
codimension $r\geq 2$ in $\R^n$. We choose a smooth orthonormal basis
$\nu_1(y),\ldots,\nu_r(y)$ of the normal space at $\sigma(y)$ and set
\begin{equation}\label{avybc:coords}
 X(y,z)=\sigma(y)+\sum_{i=1}^r z_i\nu_i(y).
\end{equation}
The map \eqref{avybc:coords} defines coordinates near $z=0$. If the
submanifold is a single point, then $r=n$ and we omit the variable $y$.
The first setting is the special case of \eqref{avybc:coords} in which
$r=n$, $\sigma=0$, and the variable $y$ is omitted. In both settings, we
write
\[
 S=z\cdot z,\qquad E=\sum_{i=1}^r z_i\partial_{z_i}.
\]
Here gradients are taken with respect to the Euclidean variable $X$. We
have
\begin{equation}\label{avybc:normal}
 \nabla S=2(X-\sigma),\qquad \nabla S\cdot\nabla=2E,\qquad
 \nabla S\cdot\nabla S=4S.
\end{equation}
Indeed, for real $X$ we have $S=|X-\sigma(y)|^2$, $X-\sigma(y)$ is
orthogonal to every derivative $\partial_{y_j}\sigma$, and
$\partial_{z_i}X=\nu_i(y)$ for $i=1,\ldots,r$.

For a real polynomial $v$, we now introduce a new variable $s$
independent of $z$, and we write
\begin{equation}\label{avybc:reduction}
 v(X(y,z))=A(y,z,S),\qquad A(y,z,s)=\sum_{j,b\geq 0}s^j A_{jb}(y,z).
\end{equation}
This sum is finite. Each $A_{jb}(y,z)$ is a polynomial in $z$,
homogeneous of degree $b$ and of degree at most one in $z_r$, with
smooth coefficients in $y$. To obtain \eqref{avybc:reduction}, we
repeatedly replace $z_r^2$ by $s-\sum_{i<r}z_i^2$. In other words, we
divide by the monic polynomial $z_r^2+\sum_{i<r}z_i^2-s$ in $z_r$, and
we obtain a unique remainder. If we assign degree two to $s$, then this
procedure preserves the degree $2j+b$.

We note that for fixed $y$, if $A_{jb}(y,\cdot)$ is not identically
zero, then there exists a nonzero vector $\xi\in\C^r$ such that
$\xi\cdot\xi=0$ and $A_{jb}(y,\xi)\ne 0$. Indeed, we write
$A_{jb}(y,z)=B_1(z')+z_r B_2(z')$, where $z'=(z_1,\ldots,z_{r-1})$. If
$A_{jb}(y,z)=0$ for all $z\in\C^r$ with $z\cdot z=0$, then setting
$z_r=\pm i|z'|$ for any real $z'\ne 0$, we get $B_1(z')=0$ and
$B_2(z')=0$. It follows from this that $A_{jb}(y,\cdot)$ vanishes
identically. This argument also works when $r=2$.

\begin{lemma}\label{avybc:cone}
Let $v$ be a real polynomial satisfying $G(v)\mid q(v)$, let $A$ be
defined by \eqref{avybc:reduction}, and let $D\geq 1$ be an integer.
Suppose that one of the following two cases holds.
\begin{enumerate}[label=(\alph*)]
\item We are in the first setting $X=z$, with $0<\beta<2$ and
$t\to\infty$.
\item We are in the second setting \eqref{avybc:coords}, with $\beta>2$
and $t\downarrow 0$.
\end{enumerate}
Suppose that each term $t^{b+\beta j-\beta D}s^j A_{jb}(y,z)$ of
$t^{-\beta D}A(y,tz,t^\beta s)$ has a finite limit, for every $y\in U_0$
in case~(b), and let $A_0(y,z,s)$ denote the limit
\[
 t^{-\beta D}A(y,tz,t^\beta s)\longrightarrow A_0(y,z,s).
\]
Let $y\in U_0$ be fixed in case~(b), and let $\xi\in\C^r$ be a nonzero
vector with $\xi\cdot\xi=0$. If the polynomial $V(s)=A_0(y,\xi,s)$ has
degree $D$, then there exist constants $a\in\C\setminus\{0\}$ and
$b_*\in\C$ such that
\[
 V(s)=a(s-b_*)^D.
\]
Moreover, if $\beta\ne 1$, then $b_*=0$.
\end{lemma}

\begin{proof}
We first express $G(v)$ and $2q(v)$ in terms of the variables $(y,z,s)$
before setting $z=\xi$. For smooth functions $F$ and $\Psi$ of
$(y,z,s)$, we define
\begin{equation}\label{avybc:Bdef}
 \AVYB(F,\Psi)=\nabla_X F\cdot\nabla_X \Psi
     +2(EF)\Psi_s+2(E\Psi)F_s+4s F_s \Psi_s.
\end{equation}
In the first term of \eqref{avybc:Bdef}, the variable $s$ is held fixed
when taking the gradient in $X$. We apply the chain rule to $F(y,z,S)$
and $\Psi(y,z,S)$ and use \eqref{avybc:normal}. Using this, we obtain
\begin{equation}\label{avybc:Beval}
 \AVYB(F,\Psi)(y,z,S)
 =\nabla\big(F(y,z,S)\big)\cdot\nabla\big(\Psi(y,z,S)\big).
\end{equation}

To determine which terms remain in the limit, we let $\alpha$ and
$\gamma$ be real numbers and set
\[
 F_t(y,z,s)=t^{-\alpha} F(y,tz,t^\beta s),\qquad
 \Psi_t(y,z,s)=t^{-\gamma} \Psi(y,tz,t^\beta s).
\]
We set $M_X=(DX)^T DX$. In case~(a), we have $M_X=I$. In case~(b), the
matrix $M_X(y,z)$ is polynomial in $z$ with smooth coefficients in $y$,
and it is invertible at $z=0$. Expressing $\nabla_X F\cdot\nabla_X\Psi$
through $M_X^{-1}(y,z)$ extends \eqref{avybc:Bdef} to functions that are
smooth in $y$ and rational in $(z,s)$ wherever $\det M_X(y,z)\ne 0$.

Suppose that $F_t$ and $\Psi_t$, together with their derivatives,
converge uniformly on compact subsets of $\C^n\times\C$ in case~(a), or
of $U_0\times\C^r\times\C$ in case~(b), to limits $F_0$ and $\Psi_0$. We
evaluate \eqref{avybc:Bdef} at $(y,tz,t^\beta s)$ and multiply by
$t^{-(\alpha+\gamma-\beta)}$. Using the chain rule, we see that the
first term of \eqref{avybc:Bdef} becomes
\begin{equation}\label{avybc:metric}
 t^{\beta-2}
 \begin{pmatrix}t\partial_y F_t\\ \partial_z F_t\end{pmatrix}^{T}
 M_X^{-1}(y,tz)
 \begin{pmatrix}t\partial_y \Psi_t\\ \partial_z \Psi_t\end{pmatrix}.
\end{equation}
Here the derivative vectors are written as columns. In case~(a), we have
$M_X=I$ and there are no $y$-derivatives. Since $\beta<2$, we have
$t^{\beta-2}\to 0$ as $t\to\infty$. In case~(b), the entries of
$M_X^{-1}(y,tz)$ are rational functions of $tz$ with smooth coefficients
in $y$ whose common denominator $\det M_X(y,tz)$ is nonzero at $tz=0$.
Therefore these entries and their derivatives are bounded on compact
sets of $(y,z)\in U_0\times\C^r$ for all sufficiently small $t>0$. Since
$\beta>2$, we have $t^{\beta-2}\to 0$ as $t\downarrow 0$. It follows
from this that in both cases, \eqref{avybc:metric} and all of its
derivatives tend to zero uniformly on compact sets.

After multiplying \eqref{avybc:Bdef} by $t^{-(\alpha+\gamma-\beta)}$,
the remaining three terms become
\begin{equation}\label{avybc:rem3}
 2(EF_t)(\Psi_t)_s+2(E\Psi_t)(F_t)_s+4s(F_t)_s(\Psi_t)_s.
\end{equation}
Passing to the limit in \eqref{avybc:rem3}, we obtain
$2(EF_0)(\Psi_0)_s+2(E\Psi_0)(F_0)_s+4s(F_0)_s(\Psi_0)_s$. Suppose in
addition that $F_0$ and $\Psi_0$ satisfy
\begin{equation}\label{avybc:wh}
 (E+\beta s\partial_s)F_0=\alpha F_0,\qquad
 (E+\beta s\partial_s)\Psi_0=\gamma \Psi_0.
\end{equation}
We use \eqref{avybc:wh} to replace $EF_0$ and $E\Psi_0$ in the limit of
\eqref{avybc:rem3}. Hence
$t^{-(\alpha+\gamma-\beta)}\AVYB(F,\Psi)(y,tz,t^\beta s)$ and its
derivatives converge uniformly on compact sets to
\begin{equation}\label{avybc:pair}
 2\alpha F_0(\Psi_0)_s+2\gamma \Psi_0(F_0)_s
          +4(1-\beta)s(F_0)_s(\Psi_0)_s.
\end{equation}
Direct differentiation shows that \eqref{avybc:pair} also satisfies the
identity in \eqref{avybc:wh}, with $\alpha$ replaced by
$\alpha+\gamma-\beta$.

We now apply this calculation to the polynomial $A$ in
\eqref{avybc:reduction}, and we define $C=\AVYB(A,A)$ and
$J=\AVYB(A,C)$. By \eqref{avybc:Beval}, for real $z$ near $0$ in
case~(b), and for all real $z$ in case~(a), we have
\begin{equation}\label{avybc:CJ}
 C(y,z,S)=G(v)\big(X(y,z)\big),\qquad
 J(y,z,S)=2q(v)\big(X(y,z)\big).
\end{equation}
Each term of $t^{-\beta D}A(y,tz,t^\beta s)$ has the factor
$t^{b+\beta j-\beta D}$. Since this sum is finite and each term has a
finite limit, any coefficient $A_{jb}$ for which $t^{b+\beta j-\beta D}$
tends to infinity must vanish identically. Thus
$t^{-\beta D}A(y,tz,t^\beta s)$ and all of its derivatives converge
uniformly on compact sets of complex $(z,s)$ to $A_0$. Moreover, only
terms with $b+\beta j=\beta D$ remain in $A_0$, so $A_0$ satisfies
\eqref{avybc:wh} with $\alpha=\beta D$.

We first apply \eqref{avybc:pair} to the pair $(A,A)$ with
$\alpha=\gamma=\beta D$. It follows that
$t^{-\beta(2D-1)}C(y,tz,t^\beta s)$ and its derivatives converge
uniformly on compact sets of complex $(z,s)$ to a limit $C_0$, which
satisfies \eqref{avybc:wh} with exponent $\beta(2D-1)$. Next we apply
\eqref{avybc:pair} to the pair $(A,C)$ with $\alpha=\beta D$ and
$\gamma=\beta(2D-1)$. Thus $t^{-\beta(3D-2)}J(y,tz,t^\beta s)$ also
converges uniformly on compact sets of complex $(z,s)$. We denote by
$G_0(s)$ and $J_0(s)$ the limits of $t^{-\beta(2D-1)}C(y,tz,t^\beta s)$
and $t^{-\beta(3D-2)}J(y,tz,t^\beta s)$ at $z=\xi$. From
\eqref{avybc:pair}, we obtain
\begin{align}
 G_0&=4V'\big[\beta D V+(1-\beta)sV'\big],\label{avybc:L}\\
 J_0&=2\big[\beta D V+2(1-\beta)sV'\big]G_0'
       +2\beta(2D-1)V'G_0.\label{avybc:J}
\end{align}
Here primes denote derivatives with respect to $s$. We let $a\ne 0$ be
the leading coefficient of $V$. From \eqref{avybc:L}, we see that the
leading coefficient of $G_0$ is $4D^2a^2\ne 0$.

To use the divisibility $G(v)\mid q(v)$, we evaluate \eqref{avybc:CJ} at
a complex vector $z_t$ satisfying $z_t\cdot z_t=t^\beta s$. To this end,
we set
\[
 \eta=\frac{\bar\xi}{2\,\xi\cdot\bar\xi},\qquad
 z_t=t\xi+t^{\beta-1}s\eta.
\]
Since $\xi\cdot\xi=0$, we also have $\eta\cdot\eta=0$ and
$2\xi\cdot\eta=1$. Using this, we get $z_t\cdot z_t=t^\beta s$.
Moreover, we have $z_t/t=\xi+t^{\beta-2}s\eta\to\xi$ in both cases~(a)
and~(b). For fixed $y$, the identities in \eqref{avybc:CJ} are rational
in $z$, with a denominator that is nonzero at $z_t$ for all sufficiently
large $t$ in case~(a) and all sufficiently small $t>0$ in case~(b).
Since \eqref{avybc:CJ} holds for real $z$ near $0$ in case~(b) and for
all real $z$ in case~(a), it holds as a rational identity in $z$ and
therefore holds at $z=z_t$. Using the uniform convergence on compact
sets of complex $(z,s)$ with $z=z_t/t\to\xi$, we see that $G_0(s)$ and
$J_0(s)$ are the limits of $t^{-\beta(2D-1)}G(v)(X(y,z_t))$ and
$t^{-\beta(3D-2)}2q(v)(X(y,z_t))$, respectively.

Since $G(v)\mid q(v)$, we can write $2q(v)=K G(v)$ for a polynomial $K$.
For each $t$, the function $s\mapsto t^{-\beta(D-1)}K(X(y,z_t))$ is a
polynomial in $s$ whose degree is bounded independently of $t$. Wherever
$G_0(s)\ne 0$, these polynomials converge to $J_0(s)/G_0(s)$. By
Lagrange interpolation at sufficiently many points where $G_0(s)\ne 0$,
we see that $J_0/G_0$ is a polynomial. We set
\begin{equation}\label{avybc:Q0}
 Q_0(s)=\beta D V(s)+2(1-\beta)sV'(s).
\end{equation}
Using \eqref{avybc:J} and \eqref{avybc:Q0}, we obtain
\[
 G_0\mid Q_0 G_0'.
\]
At every root of $G_0$, the multiplicity in $G_0'$ is strictly smaller
than the multiplicity in $G_0$. It follows from this that $Q_0$ vanishes
at every root of $G_0$. By \eqref{avybc:L}, every root of $V'$ is a root
of $G_0$, so $Q_0$ vanishes at every root of $V'$. Using
\eqref{avybc:Q0} and $\beta D\ne 0$, we see that every root of $V'$ is
also a root of $V$.

We let $N$ be the number of distinct roots of $V$ in $\C$. If a root has
multiplicity $m_i$ in $V$, then it has multiplicity $m_i-1$ in $V'$.
Summing over the $N$ distinct roots, we find that the total multiplicity
of the roots of $V$ inside $V'$ is $D-N$. Since every root of $V'$ is a
root of $V$ and $\deg V'=D-1$, we obtain $D-N=D-1$. Hence $N=1$, so
$V(s)=a(s-b_*)^D$ for some $b_*\in\C$. Using this in \eqref{avybc:L}, we
get
\[
 G_0(s)=4a^2D^2(s-b_*)^{2D-2}(s-\beta b_*).
\]
In particular, $s=\beta b_*$ is a root of $G_0$, so $Q_0(\beta b_*)=0$.
On the other hand, using $V(s)=a(s-b_*)^D$ in \eqref{avybc:Q0}, we
obtain
\[
 Q_0(\beta b_*)=aD(\beta b_*-b_*)^{D-1}\beta b_*(1-\beta).
\]
If $\beta\ne 1$ and $b_*\ne 0$, then $Q_0(\beta b_*)\ne 0$, and we reach
a contradiction. Thus $b_*=0$ whenever $\beta\ne 1$.
\end{proof}

\begin{proof}[Proof of Theorem~\ref{avybc:thmb}]
We first assume that $G(u)\mid q(u)$. We work in the first setting $X=z$
of \eqref{avybc:reduction} and write $A_{m-1,1}(z)=w\cdot z$ for some
$w\in\R^n$. When we replace $u(z)$ by $u(z+a)$ for a vector $a\in\R^n$,
the homogeneous part of degree $2m-1$ changes by adding
$2mc|z|^{2m-2}(a\cdot z)$. Thus we choose $a=-w/(2mc)$, and we obtain
$A_{m-1,1}=0$ for the translated polynomial $u(z+a)$. Translation does
not change the divisibility $G(u)\mid q(u)$. For this translated
polynomial, \eqref{avybc:reduction} takes the form
\begin{equation}\label{avybc:thmb_A}
 A(z,s)=cs^m+\sum_{2j+b<2m}s^j A_{jb}(z).
\end{equation}

Suppose to the contrary that some coefficient $A_{jb}$ in
\eqref{avybc:thmb_A} with $b>0$ is not identically zero. We set
\[
 \beta=\max\left\{\frac b{m-j}: b>0,\ A_{jb}\not\equiv 0\right\}.
\]
Since $b>0$ and $2j+b<2m$, we have $0<\beta<2$. For every term in
\eqref{avybc:thmb_A}, we have $\beta j+b\leq\beta m$. Using this, we
obtain as $t\to\infty$ that
\begin{equation}\label{avybc:thmb_lim}
 t^{-\beta m}A(tz,t^\beta s)\longrightarrow
 cs^m+\sum_{\substack{j<m\\\beta j+b=\beta m}}s^j A_{jb}(z).
\end{equation}
We choose a pair $(j_0,b_0)$ attaining the maximum $\beta$. By the
observation after \eqref{avybc:reduction}, there exists a nonzero vector
$\xi\in\C^n$ with $\xi\cdot\xi=0$ such that $A_{j_0b_0}(\xi)\ne 0$. For
each $j<m$, at most one value of $b$ satisfies $\beta j+b=\beta m$.
Hence when we evaluate the right-hand side of \eqref{avybc:thmb_lim} at
$z=\xi$, the leading term is $cs^m$ and the coefficient of $s^{j_0}$ is
$A_{j_0b_0}(\xi)\ne 0$.

By Lemma~\ref{avybc:cone} in case~(a) with $D=m$, the limit polynomial
at $z=\xi$ equals $c(s-b_*)^m$ for some $b_*\in\C$. Since its
coefficient of $s^{j_0}$ is nonzero and $j_0<m$, we must have
$b_*\ne 0$. By Lemma~\ref{avybc:cone}, it follows that $\beta=1$. The
coefficient of $s^{m-1}$ in $c(s-b_*)^m$ is $-mcb_*\ne 0$. On the other
hand, when $\beta=1$, the coefficient of $s^{m-1}$ in
\eqref{avybc:thmb_lim} at $z=\xi$ is $A_{m-1,1}(\xi)=0$. We reach a
contradiction. Therefore every $A_{jb}$ with $b>0$ vanishes identically,
so $u(z+a)=P(|z|^2)$ for a real polynomial $P$. Equivalently,
$u(x)=P(|x-a|^2)$.

Conversely, suppose that $u(x)=P(s)$, where $s=|x-a|^2$. By direct
differentiation, we obtain
\[
 G(u)=4sP'(s)^2,\qquad q(u)=\big(2P'(s)+4sP''(s)\big)G(u).
\]
These are polynomial identities on $\R^n$, so $G(u)\mid q(u)$.
\end{proof}

\subsection*{The exponent and the first term at an extremum}

We now turn to Theorem~\ref{avybc:thmc}. From Theorem~\ref{thm:main} and
\eqref{eq:list}, if $P$ is a nonzero real homogeneous polynomial of
degree $d\geq 2$ with $G(P)\mid q(P)$, then after an orthogonal change
of coordinates we have
\begin{equation}\label{avybc:forms}
 P=A x_1^d\quad\text{or}\quad
 P=A(x_1^2+\cdots+x_r^2)^{d/2},\qquad 2\leq r\leq n.
\end{equation}
Here $A\ne 0$, and $d$ is even in the second case. As in
Corollary~\ref{cor:p}, the polynomial $F_p(P)=G(P)\Delta P+(p-2)q(P)$
cannot vanish identically for any nonzero real homogeneous polynomial
$P$ of degree $d\geq 2$. Indeed, if $F_p(P)=0$, then $G(P)\mid q(P)$
because $p\ne 2$, so $P$ has one of the forms in \eqref{avybc:forms}.
Setting $r=1$ in the first case and evaluating \eqref{eq:radial} at the
first standard basis vector $e_1=(1,0,\ldots,0)$, we obtain
\begin{equation}\label{avybc:Fpe1}
 F_p(P)(e_1)=(Ad)^3\big[r-1+(p-1)(d-1)\big]\ne 0.
\end{equation}

We let $u$ be a polynomial solution of \eqref{avybc:problem}, and we set
$G=G(u)$ and $B=-F_p(u)$. Since $f>0$ in $\Omega$, the polynomial $u$ is
nonconstant. On the nonempty open subset of $\Omega$ where $G>0$, the
equation in \eqref{avybc:problem} holds pointwise. Expanding the
divergence, we obtain
\begin{equation}\label{avybc:basic}
 B=fG^{(4-p)/2}.
\end{equation}
Because $u$ is nonconstant and $u=0$ on $\partial\Omega$, the function
$|u|$ attains a positive maximum in $\Omega$. Thus $u$ has an interior
local extremum. At any interior local extremum $b\in\Omega$, we let
$P_j$ be the first nonzero term in the Taylor expansion of
$u(b+x)-u(b)$. Since $b$ is a local extremum, we have $j\geq 2$ and
$P_j$ does not change sign, so $j$ is even. As shown above, we can
choose a vector $v\in\R^n$ with $F_p(P_j)(v)\ne 0$. Then
$G(P_j)(v)>0$, and as $t\downarrow 0$ we obtain
\[
 B(b+tv)=t^{3j-4}\big(-F_p(P_j)(v)+o(1)\big),\qquad
 G(b+tv)=t^{2j-2}\big(G(P_j)(v)+o(1)\big).
\]
Substituting these expansions into \eqref{avybc:basic} and using
$f(b)>0$, we compare powers of $t$ and get $3j-4=(4-p)(j-1)$. Since
$j\geq 2$ is even and $p\ne 2$, it follows from this that
\begin{equation}\label{avybc:exponent}
 j=2k,\qquad p=\frac{2k}{2k-1},\qquad k\geq 2.
\end{equation}
In particular, the order $2k$ is the same at every interior local
extremum of $u$.

We set $\ell=2k-1$. Using \eqref{avybc:exponent}, we have
$(4-p)/2=(3\ell-1)/(2\ell)$. Raising both sides of \eqref{avybc:basic}
to the power $2\ell$, we obtain
\begin{equation}\label{avybc:power}
 B^{2\ell}=f^{2\ell}G^{3\ell-1}
\end{equation}
on the nonempty open set $\{x\in\Omega:G(x)>0\}$. Because both sides of
\eqref{avybc:power} are polynomials, \eqref{avybc:power} holds on all of
$\R^n$. If an irreducible polynomial divides $G$ with multiplicity $e$,
then because $B$ and $f$ both appear to the power $2\ell$ in
\eqref{avybc:power}, we obtain $2\ell\mid(3\ell-1)e$. Since
$\gcd(\ell,3\ell-1)=1$, it follows that $\ell\mid e$. From
\eqref{avybc:power}, we also see that the multiplicity of this factor in
$B$ is at least $e$, because $3\ell-1\geq 2\ell$. Since $\ell$ is odd
and $G\geq 0$ on $\R^n$, it follows from unique factorization that there
is a real polynomial $L$ such that
\begin{equation}\label{avybc:powerroot}
 G=L^\ell,\qquad L\geq 0,\qquad G\mid B,\qquad G\mid q(u).
\end{equation}
Here the last relation follows from $B=-G\Delta u-(p-2)q(u)$ and
$p\ne 2$.

We set $d=\deg u$, and we denote by $u_d$ the homogeneous part of $u$ of
degree $d$. Both $P_{2k}$ and $u_d$ satisfy the same divisibility
condition. Indeed, by \eqref{avybc:powerroot} we can write $q(u)=KG$ for
a polynomial $K$. If $K=0$, then $q(P_{2k})=0$ and $q(u_d)=0$, so the
divisibility holds trivially. If $K\ne 0$, then comparing the lowest
orders at $b$ in $q(u)=KG$, we obtain $\ord_b K\geq 2k-2$, where
$\ord_b$ denotes the order of vanishing at $b$. Comparing the highest
degrees, we also obtain $\deg K\leq d-2$. Comparing the homogeneous
terms of degree $6k-4$ in $q(u)=KG$ at $b$, we get
$G(P_{2k})\mid q(P_{2k})$. Comparing the homogeneous terms of highest
degree $3d-4$ in $q(u)=KG$, we get $G(u_d)\mid q(u_d)$. Therefore
\eqref{avybc:forms} applies to both $P_{2k}$ and $u_d$.

Applying \eqref{avybc:forms} to $P_{2k}$, we find orthogonal coordinates
$x=(z,y)$, with $z\in\R^r$ and $1\leq r\leq n$, such that
\begin{equation}\label{avybc:local}
 P_{2k}(x)=\frac{c}{2k}|z|^{2k},\qquad
 L(b+x)=h|z|^2+O(|x|^3),\qquad h^\ell=c^2,\quad h>0.
\end{equation}
Here the expansion of $L$ follows by taking the lowest homogeneous terms
in $G=L^\ell$ from \eqref{avybc:powerroot}. Using \eqref{avybc:Fpe1},
\eqref{avybc:exponent}, and \eqref{avybc:local} in \eqref{avybc:basic}
along $b+te_1$ as $t\downarrow 0$, we compare leading coefficients and
obtain $-rc^3=f(b)|c|^{4-p}$. Since $f(b)>0$, we get
\[
 c=-\left(\frac{f(b)}{r}\right)^\ell<0.
\]
In particular, $P_{2k}\leq 0$, so $b$ cannot be a local minimum. Hence
$u$ has no interior local minimum in $\Omega$. Since $u=0$ on
$\partial\Omega$ and $u$ is nonconstant, it follows that $u>0$ in
$\Omega$.

\subsection*{The set of maxima}

We set $M=\max_{\overline\Omega}u$ and $\AVYM=\{x\in\Omega:u(x)=M\}$.
Since $u>0$ in $\Omega$ and $u=0$ on $\partial\Omega$, the set $\AVYM$
is a nonempty compact subset of $\Omega$.

\begin{lemma}\label{avybc:smooth}
Every connected component of $\AVYM$ is a smooth compact submanifold
without boundary. Its normal space at each point $b\in\AVYM$ is the
$z$-space in \eqref{avybc:local}, and its codimension is at least two.
\end{lemma}

\begin{proof}
We fix $b\in\AVYM$. By a translation, we may assume that $b=0$. If
$r=n$, then $u(x)<M$ for small $x\ne 0$ by \eqref{avybc:local}. Thus $0$
is an isolated point of $\AVYM$, so $\{0\}$ is a compact
zero-dimensional smooth submanifold with normal space $\R^n$ and
codimension $n\geq 2$. Suppose now that $1\leq r<n$. By
\eqref{avybc:local}, the Hessian of $L$ with respect to $z$ is positive
definite near $0$. We apply the implicit function theorem to the
equation $\nabla_z L(z,y)=0$. Using this, we obtain a smooth function
$z=\phi(y)$ near $y=0$ such that $\nabla_z L(\phi(y),y)=0$,
$\phi(0)=0$, and $D\phi(0)=0$. We set
\[
 \psi(y)=L(\phi(y),y).
\]
By \eqref{avybc:powerroot} and \eqref{avybc:local}, we have
$\psi\geq 0$, $\psi(0)=0$, $\nabla\psi(0)=0$, and $D^2\psi(0)=0$. We
claim that $\psi$ vanishes identically near $0$.

Suppose to the contrary that there is a sequence $y_i\to 0$ with
$\delta_i=\sqrt{\psi(y_i)}>0$. We first show that
$|\nabla\psi(y_i)|=o(\delta_i)$. If $\nabla\psi(y_i)\ne 0$, we choose
the unit vector $e_i=-\nabla\psi(y_i)/|\nabla\psi(y_i)|$, and if
$\nabla\psi(y_i)=0$, we choose any unit vector $e_i$. We fix $T>0$.
Since $D^2\psi(0)=0$, using Taylor's theorem at $y_i$, we obtain
\[
 0\leq \psi(y_i+T\delta_i e_i)=\delta_i^2-T\delta_i|\nabla\psi(y_i)|+
 o(\delta_i^2).
\]
It follows from this that
$\limsup_i|\nabla\psi(y_i)|/\delta_i\leq 1/T$ for every $T>0$, so
$|\nabla\psi(y_i)|=o(\delta_i)$. We set $a_i=(\phi(y_i),y_i)$. Because
$\nabla_z L(a_i)=0$, we have
$\nabla L(a_i)=(0,\nabla\psi(y_i))=o(\delta_i)$. Using Taylor's theorem
for $L$ at $a_i$ together with \eqref{avybc:local}, we see that
\[
 L_i(x)=\delta_i^{-2}L(a_i+\delta_i x)\longrightarrow 1+h|z|^2
\]
uniformly on compact sets.

We next define
\[
 U_i(x)=\delta_i^{-2k}\big(u(a_i+\delta_i x)-u(a_i)\big).
\]
Using \eqref{avybc:powerroot}, we obtain $|\nabla U_i|^2=L_i^\ell$. Each
$U_i$ is a polynomial of degree at most $d$ with $U_i(0)=0$, and the
gradients $\nabla U_i$ are uniformly bounded on each fixed ball. Hence
the polynomials $U_i$ are uniformly bounded on each fixed ball. Since
the polynomials of degree at most $d$ form a finite-dimensional space,
there is a subsequence converging coefficient by coefficient to a
polynomial $U$. Expanding $u(a_i+\delta_i x)-u(a_i)$ by Taylor's theorem
at $a_i$, we see that all terms of degree greater than $2k$ tend to
zero, and the homogeneous part of degree $2k$ tends to $P_{2k}$. Using
this, we obtain
\begin{equation}\label{avybc:Ulim}
 |\nabla U|^2=(1+h|z|^2)^\ell,\qquad
 U_{2k}=\frac{c}{2k}|z|^{2k}.
\end{equation}
Here $U_{2k}$ is the homogeneous part of $U$ of degree $2k$, and
$\deg U=2k$.

For each fixed $z$, every first partial derivative of $U$ is bounded as
a function of $y$ by \eqref{avybc:Ulim}. Since it is a polynomial in
$y$, it must be independent of $y$. In particular, $\nabla_y U$ depends
only on $z$, and $\nabla_z U$ depends only on $z$. Because mixed partial
derivatives of $U$ are equal, $\nabla_y U$ is a constant vector $b_0$.
It follows from this that $U(z,y)=V(z)+b_0\cdot y$ for a polynomial $V$
with $V(0)=0$.

We now show that $V$ is radial. We let $O$ be any orthogonal linear map
of $\R^r$. From \eqref{avybc:Ulim}, we have
$|\nabla(V\circ O)|^2=|\nabla V|^2$, and both $V$ and $V\circ O$ have
the same highest homogeneous term $\frac{c}{2k}|z|^{2k}$. Hence
\begin{equation}\label{avybc:Vorth}
 \nabla(V+V\circ O)\cdot\nabla(V-V\circ O)=0.
\end{equation}
Suppose that $V-V\circ O$ has positive degree $j\geq 1$, and let $Q_j$
be its highest homogeneous term. Using Euler's identity, we find that
the homogeneous part of degree $2k+j-2$ on the left-hand side of
\eqref{avybc:Vorth} is $2cj|z|^{2k-2}Q_j$. Since $c\ne 0$ and
$j\geq 1$, this contradicts \eqref{avybc:Vorth}. Thus $V-V\circ O$ is
constant. Because $V(0)=0$, we obtain $V\circ O=V$, so $V$ is radial.
Restricting $V$ to a line through $0$, we see that $V$ is an even
polynomial of $|z|$, so $V(z)=W(|z|^2)$ for a polynomial $W$ in one
variable. This also holds when $r=1$. Since $V(z)=W(|z|^2)$ satisfies
$\nabla V(0)=0$, evaluating the first identity in \eqref{avybc:Ulim} at
$z=0$, we get $|b_0|^2=1$. Using $V(z)=W(|z|^2)$ and $|b_0|^2=1$ in
\eqref{avybc:Ulim}, we obtain
\[
 4sW'(s)^2=(1+hs)^\ell-1.
\]
Since $\ell\geq 3$ and $h>0$, the right-hand side has a simple nonzero
complex root. On the other hand, every nonzero root of the left-hand
side has even multiplicity. We reach a contradiction, which proves that
$\psi=0$ near $0$.

Because $L$ is strictly convex in $z$ near $0$ and
$\nabla_z L(\phi(y),y)=0$, it follows from $\psi=0$ that near $0$, the
zero set $\{L=0\}$ coincides with the graph $z=\phi(y)$. By
\eqref{avybc:powerroot}, we have $\nabla u=0$ on this graph, so $u$ is
constant on the graph and hence $u=M$ there. Conversely, at every point
of $\AVYM$ we have $\nabla u=0$, and therefore $L=0$ by
\eqref{avybc:powerroot}. Thus near $0$, the set $\AVYM$ coincides with
the connected smooth graph $z=\phi(y)$, and since $D\phi(0)=0$, its
normal space at $0$ is the $z$-space. In particular, each connected
component $C$ of $\AVYM$ is both open and closed in the compact set
$\AVYM$, so $C$ agrees with $\AVYM$ near each of its points and is a
smooth compact submanifold without boundary.

It remains to show that every connected component $C$ of $\AVYM$ has
codimension at least two. Suppose to the contrary that $C$ has
codimension one. By the Jordan--Brouwer separation theorem for a compact
connected smooth hypersurface, $\R^n\setminus C$ has two connected
components, and each has boundary $C$. Since $\partial\Omega$ is
connected and disjoint from $C$, it lies in one of these two components.
We let $\Omega_1$ be the other component, so
$\Omega_1\cap\partial\Omega=\varnothing$. Near any point of
$C\subset\Omega$, the open set $\Omega$ meets $\Omega_1$. Since
$\Omega_1$ is connected and does not meet $\partial\Omega$, we obtain
$\Omega_1\subset\Omega$. In particular, $\Omega_1$ is bounded. On
$\partial\Omega_1=C$, we have $u=M$. Since $u$ is nonconstant on every
nonempty open set and $u\leq M$ in $\Omega_1$, the function $u$ attains
an interior local minimum in $\Omega_1$. This contradicts the fact
proved above that $u$ has no interior local minimum in $\Omega$.
\end{proof}

\subsection*{The highest homogeneous term}

We fix a connected component $C$ of $\AVYM$. For $x\in C$, we write
$N_xC$ for the normal space to $C$ at $x$. We say that $\zeta\in\C^n$ is
a complex normal vector at $x$ if $\zeta=v+iw$ for some $v,w\in N_xC$.

\begin{lemma}\label{avybc:lines}
If $\zeta$ is a complex normal vector at $x\in C$ and
$\zeta\cdot\zeta=0$, then
\[
 u(x+t\zeta)=M\qquad\text{for all }t\in\C.
\]
\end{lemma}

\begin{proof}
By Lemma~\ref{avybc:smooth}, $C$ is a smooth submanifold of codimension
$r\geq 2$. Near $x$, we use the coordinates \eqref{avybc:coords} with
$y\in U_0$, where $y$ is omitted if $C$ is a single point, and we apply
\eqref{avybc:reduction} to the polynomial $v=u-M$. Using
Lemma~\ref{avybc:smooth} and \eqref{avybc:local}, we obtain
\begin{equation}\label{avybc:lines_A}
 A(y,z,s)=\frac{c(y)}{2k}s^k+\sum_{2j+b>2k}s^j A_{jb}(y,z),
 \qquad c(y)<0.
\end{equation}
Suppose to the contrary that some coefficient $A_{jb}$ in
\eqref{avybc:lines_A} with $j<k$ does not vanish identically for
$y\in U_0$. We set
\[
 \beta=\min\left\{\frac b{k-j}: j<k,\ A_{jb}\not\equiv 0
                     \text{ on }U_0\right\}.
\]
Since $2j+b>2k$ and $j<k$, we have $\beta>2$. Moreover, we have
$\beta j+b\geq\beta k$ for every term in \eqref{avybc:lines_A}. Using
this, we obtain as $t\downarrow 0$ that
\begin{equation}\label{avybc:lines_lim}
 t^{-\beta k} A(y,tz,t^\beta s)\longrightarrow
 \frac{c(y)}{2k}s^k+
 \sum_{\substack{j<k\\\beta j+b=\beta k}}s^j A_{jb}(y,z).
\end{equation}
We choose a pair $(j_0,b_0)$ attaining the minimum $\beta$, and we fix
$y\in U_0$ such that $A_{j_0b_0}(y,\cdot)$ is not identically zero. By
the observation after \eqref{avybc:reduction}, there exists a nonzero
vector $\xi\in\C^r$ with $\xi\cdot\xi=0$ such that
$A_{j_0b_0}(y,\xi)\ne 0$. For each $j<k$, at most one value of $b$
satisfies $\beta j+b=\beta k$. Hence when we evaluate the right-hand
side of \eqref{avybc:lines_lim} at $(y,\xi)$, the leading term is
$\frac{c(y)}{2k}s^k$ and the coefficient of $s^{j_0}$ is
$A_{j_0b_0}(y,\xi)\ne 0$.

We now apply Lemma~\ref{avybc:cone} in case~(b) with $D=k$. Because
$\beta>2$, Lemma~\ref{avybc:cone} implies that this limit polynomial
equals $\frac{c(y)}{2k}s^k$, so all terms of degree less than $k$
vanish. We reach a contradiction. Therefore $A_{jb}=0$ for all $j<k$,
and it follows from \eqref{avybc:reduction} and \eqref{avybc:lines_A}
that $S^k$ divides $u(X(y,z))-M$ as a polynomial in $z$ for each fixed
$y\in U_0$. Since the map $z\mapsto X(y,z)$ is affine in $z$, this
polynomial divisibility holds for all $z\in\C^r$. Taking $y$ with
$\sigma(y)=x$ and choosing $z\in\C^r$ corresponding to $t\zeta$, we have
$S=z\cdot z=t^2\zeta\cdot\zeta=0$. Using this, we obtain
$u(x+t\zeta)=M$ for all $t\in\C$.
\end{proof}

\begin{lemma}\label{avybc:full}
The highest homogeneous term of $u$ is $a_0|x|^{2m}$ for some
$a_0\ne 0$ and some integer $m\geq 1$.
\end{lemma}

\begin{proof}
By \eqref{avybc:forms} applied to $u_d$, there is a nonzero real
orthogonal projection $\Pi$ on $\R^n$ such that
\begin{equation}\label{avybc:proj}
 u_d(\zeta)=0\quad\Longleftrightarrow\quad \zeta\cdot\Pi\zeta=0
       \qquad\text{for all }\zeta\in\C^n.
\end{equation}
Here we include the first form in \eqref{avybc:forms}, for which $\Pi$
has rank one. For any $x\in C$ and any orthonormal pair
$\nu,\mu\in N_xC$, we take $\zeta=\nu+i\mu$ in Lemma~\ref{avybc:lines}.
Then $\zeta\cdot\zeta=0$, so $u(x+t\zeta)=M$ for all $t\in\C$. Comparing
the coefficient of $t^d$, we get $u_d(\zeta)=0$. Using
\eqref{avybc:proj}, we obtain $\zeta\cdot\Pi\zeta=0$. Taking real and
imaginary parts, we get $\Pi\nu\cdot\nu=\Pi\mu\cdot\mu$ and
$\Pi\nu\cdot\mu=0$. Applying these two equalities to an orthonormal
basis of $N_xC$, we obtain
\begin{equation}\label{avybc:scalar}
 \Pi v\cdot w=\lambda(x)\,v\cdot w\qquad\text{for all }v,w\in N_xC,
 \qquad 0\leq\lambda(x)\leq 1.
\end{equation}
If $C$ is a single point, then $N_xC=\R^n$, so \eqref{avybc:scalar} says
that $\Pi$ is a nonzero scalar multiple of $I$. Since $\Pi^2=\Pi$, we
obtain $\Pi=I$.

Suppose now that $\Pi\ne I$ and that $C$ has positive dimension. We
choose unit vectors $e$ in the image of $\Pi$ and $e'$ in the kernel of
$\Pi$, and we set $y_0=R_0(e+e')$ with $R_0>\max_{x\in C}|x|$. We choose
a point $x\in C$ at maximum distance from $y_0$. Since
$|y_0|=\sqrt{2}R_0>|x|$, we have $r_0=|x-y_0|>0$, and we set
$\nu=(x-y_0)/r_0$. Because $x$ maximizes the distance to $y_0$ on $C$,
the vector $\nu$ belongs to $N_xC$. Moreover, since $R_0>|x|$, we have
\[
 |\Pi(x-y_0)|=|\Pi x-R_0 e|\geq R_0-|x|>0.
\]
Similarly, we have $|(I-\Pi)(x-y_0)|>0$. Hence both $\Pi\nu$ and
$(I-\Pi)\nu$ are nonzero. Using \eqref{avybc:scalar} and $\Pi^2=\Pi$, we
get $\lambda(x)=\Pi\nu\cdot\nu=|\Pi\nu|^2$, and therefore
$0<\lambda(x)<1$. For each $v\in N_xC$, we define
\[
 Tv=\Pi v-\lambda(x)v.
\]
By \eqref{avybc:scalar}, $Tv$ is orthogonal to $N_xC$, so $Tv$ is
tangent to $C$ at $x$. Using $\Pi^2=\Pi$ and \eqref{avybc:scalar}, we
also obtain $|Tv|^2=\lambda(x)(1-\lambda(x))|v|^2$.

Near $x$, we write $C$ as a graph $w\mapsto x+w+\phi(w)$ over the
tangent space to $C$ at $x$, where $\phi(w)\in N_xC$, $\phi(0)=0$, and
$D\phi(0)=0$. We set $H_\phi=D^2\phi(0)$. Since $|x+w+\phi(w)-y_0|^2$
has a local maximum at $w=0$, differentiating twice at $w=0$, we obtain
\begin{equation}\label{avybc:curv}
 \nu\cdot H_\phi(w,w)\leq -|w|^2/r_0.
\end{equation}
For any $v\in N_xC$, we define the vector $v(w)=v-D\phi(w)^T v$, where
the transpose $D\phi(w)^T$ maps $N_xC$ to the tangent space to $C$ at
$x$. For every tangent vector $h$, we have
$v(w)\cdot(h+D\phi(w)h)=0$, so $v(w)$ is normal to $C$ at
$x+w+\phi(w)$. Since $D\phi(0)=0$, we have $v(0)=v$ and
$v(w)\cdot v'(w)=v\cdot v'+O(|w|^2)$ for any $v,v'\in N_xC$.

Since $C$ has codimension at least two by Lemma~\ref{avybc:smooth}, we
can choose a unit vector $\mu\in N_xC$ orthogonal to $\nu$. We have
$|\nu(w)|^2=1+O(|w|^2)$, $|\mu(w)|^2=1+O(|w|^2)$, and
$\nu(w)\cdot\mu(w)=O(|w|^2)$. Since $0\leq\lambda\leq 1$ on $C$ by
\eqref{avybc:scalar}, applying \eqref{avybc:scalar} at $x+w+\phi(w)$ to
the pairs $(\nu(w),\nu(w))$, $(\mu(w),\mu(w))$, and $(\nu(w),\mu(w))$,
we obtain
\begin{equation}\label{avybc:O2}
 \Pi\nu(w)\cdot\nu(w)-\Pi\mu(w)\cdot\mu(w)=O(|w|^2),\qquad
 \Pi\nu(w)\cdot\mu(w)=O(|w|^2).
\end{equation}
For any $v\in N_xC$ and any tangent vectors $h$ and $\tau$ at $x$,
differentiating $v(w)\cdot\tau=-v\cdot D\phi(w)\tau$ at $w=0$ in the
direction $h$, we get $Dv(0)h\cdot\tau=-v\cdot H_\phi(h,\tau)$. Since
$Dv(0)h$ is tangent to $C$ at $x$ and $\Pi v'=Tv'+\lambda(x)v'$ for
$v'\in N_xC$, we obtain
\begin{equation}\label{avybc:DvPi}
 Dv(0)h\cdot\Pi v'=Dv(0)h\cdot Tv'=-v\cdot H_\phi(h,Tv').
\end{equation}
We now differentiate both relations in \eqref{avybc:O2} at $w=0$ in the
tangent direction $h$. Using the symmetry of $\Pi$ and
\eqref{avybc:DvPi}, we obtain
\begin{equation}\label{avybc:Brels}
 \nu\cdot H_\phi(h,T\nu)=\mu\cdot H_\phi(h,T\mu),\qquad
 \nu\cdot H_\phi(h,T\mu)=-\mu\cdot H_\phi(h,T\nu).
\end{equation}
We set $h=T\nu$ in the first equality of \eqref{avybc:Brels} and
$h=T\mu$ in the second equality of \eqref{avybc:Brels}. Using the
symmetry of $H_\phi$, we get
\[
 \nu\cdot H_\phi(T\nu,T\nu)=-\nu\cdot H_\phi(T\mu,T\mu).
\]
Because $0<\lambda(x)<1$, both $T\nu$ and $T\mu$ are nonzero tangent
vectors. Thus this contradicts \eqref{avybc:curv}. We conclude that
$\Pi=I$, and the lemma follows from \eqref{avybc:forms}.
\end{proof}

\begin{proof}[Completion of the proof of Theorem~\ref{avybc:thmc}]
We first assume that \eqref{avybc:problem} has a real polynomial
solution $u$. By \eqref{avybc:powerroot}, Lemma~\ref{avybc:full}, and
Theorem~\ref{avybc:thmb}, we obtain $u(x)=U(|x-a|^2)$ for some
$a\in\R^n$ and some real polynomial $U$ in one variable. Since $u=0$ on
$\partial\Omega$, the continuous function $x\mapsto|x-a|^2$ maps
$\partial\Omega$ into the finite set of real zeros of $U$. Because
$\partial\Omega$ is connected, $|x-a|^2$ takes a single constant value
$R^2$ on $\partial\Omega$. We have $R>0$ because a bounded nonempty open
set has more than one boundary point. Thus $\partial\Omega$ is contained
in the sphere $\partial B_R(a)$.

The complement of the sphere $\partial B_R(a)$ has two connected
components, namely the ball $B_R(a)$ and the exterior $\{x:|x-a|>R\}$.
Any connected component of $\R^n\setminus\partial B_R(a)$ that meets
$\Omega$ does not meet $\partial\Omega$, and therefore it is contained
in $\Omega$. Since $\Omega$ is bounded, it cannot contain the exterior,
so it does not meet the exterior. Since $\Omega$ is open and does not
meet the exterior, it cannot contain any point of the sphere
$\partial B_R(a)$ either. Hence $\Omega\subset B_R(a)$. Because
$\Omega$ is nonempty, it meets $B_R(a)$, so $B_R(a)\subset\Omega$ and
therefore $\Omega=B_R(a)$.

Since $u$ is radial about $a$, the left-hand side of
\eqref{avybc:problem} is invariant under rotations about $a$. Hence $f$
is also invariant under rotations about $a$ on $B_R(a)$. Restricting $f$
to any line through $a$, we see that $f(a+te)$ is an even polynomial in
$t$ for any unit vector $e$. It follows from this that
$f(x)=P(|x-a|^2)$ on $B_R(a)$ for a real polynomial $P$ in one variable,
and since both sides are polynomials, this identity holds on $\R^n$. The
formula for $p$ follows from \eqref{avybc:exponent}.

Conversely, suppose that $\Omega=B_R(a)$, $f(x)=P(|x-a|^2)$, and
$p=2k/(2k-1)$ with $k\geq 2$. We write $P(s)=\sum_j p_j s^j$ and define
\[
 Q(s)=\sum_j\frac{p_j}{n+2j}s^j,\qquad
 u(x)=\frac12\int_{|x-a|^2}^{R^2} t^{k-1}Q(t)^{2k-1}\,dt.
\]
Then $u$ is a real polynomial that vanishes on $\partial B_R(a)$. Setting
$s=|x-a|^2$, we differentiate $u$ and obtain
\begin{equation}\label{avybc:conv_grad}
 \nabla u=-s^{k-1}Q(s)^{2k-1}(x-a),\qquad
 |\nabla u|^{p-2}\nabla u=-Q(s)(x-a).
\end{equation}
The second identity in \eqref{avybc:conv_grad} also holds where
$\nabla u=0$, since both sides vanish whenever $x=a$ or $Q(s)=0$. Taking
the negative divergence of the second identity in
\eqref{avybc:conv_grad}, we get
$-\dv\big(|\nabla u|^{p-2}\nabla u\big)=nQ(s)+2sQ'(s)=P(s)=f(x)$.
Since $-Q(s)(x-a)$ is smooth, integration by parts shows that $u$ solves
\eqref{avybc:problem}.

Finally, suppose that $u_1$ and $u_2$ are two polynomial solutions of
\eqref{avybc:problem} on $B_R(a)$. Their difference $u_1-u_2$ is smooth
on $\overline{B_R(a)}$ and vanishes on $\partial B_R(a)$, so it belongs
to $W_0^{1,p}(B_R(a))$. Moreover, both $|\nabla u_1|^{p-2}\nabla u_1$
and $|\nabla u_2|^{p-2}\nabla u_2$ are continuous on $\overline{B_R(a)}$.
By the density of $C_c^\infty(B_R(a))$ in $W_0^{1,p}(B_R(a))$, we can
use $u_1-u_2$ as a test function in the weak formulations of
\eqref{avybc:problem} for $u_1$ and $u_2$ and subtract. We obtain
\[
 \int_{B_R(a)}\big(|\nabla u_1|^{p-2}\nabla u_1
  -|\nabla u_2|^{p-2}\nabla u_2\big)\cdot\nabla(u_1-u_2)\,dx=0.
\]
Since the map $\xi\mapsto|\xi|^{p-2}\xi$ is strictly monotone for $p>1$,
it follows from this that $\nabla u_1=\nabla u_2$ in $B_R(a)$. Because
$u_1=u_2=0$ on $\partial B_R(a)$, we conclude that $u_1=u_2$. In
particular, the polynomial solution of \eqref{avybc:problem} is unique
and radial about $a$.
\end{proof}

\end{document}